\documentclass[review]{elsarticle}
\usepackage{setspace}
\usepackage{hyperref}
\usepackage{dirtytalk}
\usepackage{amsmath}
\usepackage{amssymb}
\usepackage[mathlines]{lineno}
\usepackage{amsthm, mathtools, empheq}
\usepackage{paralist, mathtools}
\usepackage{caption}
\usepackage{subcaption}
\usepackage{graphics}
\usepackage{graphicx}
\usepackage{xcolor}
\usepackage{ulem}
\usepackage[title]{appendix}
\usepackage{soul} %%cross out text
\usepackage[english]{babel}
\usepackage[autostyle]{csquotes}
\usepackage{placeins}
\usepackage{enumerate, comment}
\usepackage{mathrsfs}
\usepackage{mathtools}
\usepackage{epstopdf}
\allowdisplaybreaks
\usepackage[a4paper, left=1in, right=1in, top=1in, bottom=1in]{geometry}
\newtheorem{theorem}{Theorem}[section]

\newtheorem{lemma}[theorem]{Lemma}
\newtheorem{proposition}[theorem]{Proposition}

\theoremstyle{definition}
\newtheorem{definition}[theorem]{Definition}
\newtheorem{remark}{Remark}

\newcommand{\ve}{\varepsilon}

\journal{a journal}
\begin{document}

\begin{frontmatter}

\title{Homogenization of an indefinite spectral problem in a thin periodic domain using unfolding operator}
\author[ad1]{Aditi Chattaraj\corref{mycorrespondingauthor}}

\cortext[mycorrespondingauthor]{Corresponding author}

\ead{ma22resch11005@iith.ac.in}

\address[ad1]{Department of Mathematics, Indian Institute of Technology Hyderabad, Sangareddy, Telangana, India 502284}

\begin{abstract}

We study a spectral problem for the Laplacian with a periodic sign-changing density in a thin layer-type domain of thickness of order $\ve$. The domain is bounded above and below by periodically oscillating surfaces and perforated by periodically placed holes of size $\ve$. Neumann conditions are imposed on the oscillating boundaries and the holes, and a Dirichlet condition on the lateral boundary. The sign-changing density produces two sequences of eigenvalues, one positive and one negative. Using periodic unfolding, we describe the asymptotics of both sequences depending on whether the average density is positive, negative, or zero. In the first two cases, the limit is a Dirichlet spectral problem in the limit domain, and in the zero-average case both spectra converge to that of a quadratic operator pencil.
\end{abstract}

\begin{keyword}
Homogenization, Spectral problem, Sign-changing density, Porous medium,  Thin layer, Dimension reduction, Unfolding.

\vspace{2mm}
\MSC[2020] Primary: 35B27, 35B40, 35P15, 74K20, 35J25

\end{keyword}

\end{frontmatter}

\linenumbers

%%%%%%%%%%%%%%%%%%%%%%%%%%%%%%%%%%%%%%%%%%%%%%%%%%%%%%%%%%
\nolinenumbers

\section{Introduction}
   
This paper deals with the asymptotics of the eigenvalues and eigenfunctions of the following problem posed on a thin layer-type domain containing periodically placed perforations; the domain $\Omega_\ve$ and other notation will be described in the forthcoming sections; 
\begin{equation*}
\left\{
\begin{array}{lcr}
-\Delta u_{\ve}= \lambda_\ve \, \rho_\ve (x)\,  u_\ve(x), \quad \hfill x \in \Omega_\ve,
\\[2mm]
\nabla u_\ve(x) \cdot \nu = 0, \quad \hfill x \in G_{\ve}\cup S_{\ve}^{\pm},
\\[2mm]
u_\ve(x) = 0, \quad \hfill x \in \Gamma_{\ve}.
\end{array}
\right.
\end{equation*}
The asymptotics are established for a sign-changing periodic density function $\rho$  in the cases where the average of the density function is greater than, less than, and equal to zero, for both positive and negative eigenvalues.

The domains with periodic micro-structures appear in many applications, including filtration through thin porous layers, heat conduction, wave propagation in perforated plates and membranes, and modeling of thin composite structures. In such problems, two small parameters are present: the thickness of the layers and the period of the perforations. The mathematical theory of Partial Differential Equations on thin domains, such as thin rods, thin plates, and thin shells, is explained in \cite{book_PDE_thin-Hale_Raugel} by J. K. Hale and G. Raugel. In this paper, both are controlled by a single parameter $\ve>0$, so that $\Omega_{\ve}$ is a layer of thickness of order $\ve$, perforated by an $\ve-$periodic array of inclusions.

In the homogenization of partial differential equations (PDEs), the periodic unfolding method has become a powerful and versatile tool. By linking the microscopic and macroscopic scales through a single operator, it streamlines proofs of convergence that would otherwise require more involved arguments. The method was introduced by Cioranescu, Damlamian, and Griso \cite{unflding_CRAcad-CiDaGr} and has since been extended to a wide range of domains \cite{book_unfolding}. This work has been extended to domains with holes in \cite{Donato_Cioranescu_Zaki_unfolding_perforated} by introducing an unfolding operator for the functions on perforated domains as well as a boundary unfolding operator. The generalization of the unfolding operator for domains with highly oscillating boundaries, which are smooth and periodic, is developed in \cite{SA_AKN_RP-CaclVar-2018}. The study of adapting the unfolding operator method for thin domains with periodic oscillating boundaries in two dimensions is studied by Arrieta and Villanueva-Pesqueira \cite{Arrieta_Villanueva-Pesqueira-JMAA2017},\cite{Arrieta_Nakasato_Pereira-JDE2021}, and the extension of the unfolding operator to the realm of 3D thin domains is presented in \cite{Arrieta_Villanueva_Nakasato-unflding-3D}. The introduced method enables the deduction of the effective problems across all scenarios, thereby tackling the intrinsic complexity of these domains.

 The homogenization of spectral problems in periodic media has a long history. The foundations were laid in the monograph of Bensoussan, Lions, and Papanicolaou in $1978$, \cite{Papanicolaou_Lions_Bensoussan} and in the works of Kesavan in 1979, \cite{Kesavan_spctrl_Part-I, Kesavan_spctrl_Part-II}, and Vanninathan in 1981, \cite{Vanninathan_spctrl_perforated}, who proved convergence of eigenvalues and eigenfunctions for elliptic operators with oscillating coefficients.

Homogenization of the spectral problem of an elliptic operator with a Robin boundary condition is analyzed in a perforated domain by P. Donato and Maria-Eugenia Perez-Martinez in \cite{Donato_Perez-Martinez_spctrl-Robin}. They have the same order of periodicity as their order of perforation. Homogenization of an eigenvalue problem in a two-component domain with an interfacial jump is analyzed in \cite{Donato_Eleanor_Editha_spctrl_two-cmpnt} by P. Donato, G. Eleanor and Jose Editha C.

The asymptotic behavior of a spectral problem for the Laplacian in a domain with a rapidly oscillating boundary is studied in \cite{Amirat_Chechkin_Gadylshin}. The authors have constructed the leading terms of the asymptotic expansions for the eigen-elements and verified the asymptotics. Both cases, corresponding to simple and multiple eigenvalues, are considered.

In \cite{Melnyk_spctrl_Neumann_thick_multi-juntn}, the Neumann spectral problem is studied in a thick junction: a 3D body with many $\ve$-periodic thin cylinders attached along a curve on its boundary. The limit spectrum is described by three problems: one in the body, one in the plane domain filled by the cylinders (eigenvalues of infinite multiplicity), and one for a singular integral operator on the joint zone. The authors prove Hausdorff convergence of the spectrum and justify asymptotic estimates for the eigenvalues and eigenfunctions.

In \cite{Gaudiello_Gomez_Perez_spctrl-Laplaceian-thin}, the spectral problem for the Laplacian is studied in a 3D multi-structure made of two perpendicular thin films joined together, a vertical one and a horizontal one, as both thicknesses tend to zero. The limit problems depend on the limit of the ratio of the horizontal thickness to the vertical one, with three regimes: a finite positive limit, an infinite limit, and a zero limit. The authors identify the limit problem in each regime and prove $H^{1}$-strong convergence of the eigenfunctions.

In \cite{Panasenko_Perez_spctrl_rod-structure}, the spectral problem for the Laplacian is studied in a junction of two collinear rods of thickness of order $\ve$, with widths $\ve/2$ and $\ve$. The eigenelements are approximated, up to first order as $\ve\to 0$, by those of a one-dimensional Dirichlet problem on $(-1,1)$. The authors also give an alternative approximation based on the method of asymptotic partial decomposition of the domain, which is useful for numerical computations. The technique extends to other spectral problems in thin structures.

The spectral asymptotics of a second-order elliptic operator with locally periodic coefficients and a large potential in a thin perforated domain in $\mathbb{R}^{n}$ are studied in \cite{Pankratova_Pettersson_locally_periodic_spctrl}. In \cite{K.Pettersson_localization_thin_cylinder}, the Dirichlet spectral problem for a second-order elliptic operator with locally periodic coefficients is studied in a thin cylinder with a locally periodic lateral boundary, and the spectral asymptotics are derived as its thickness tends to zero.

Homogenization has also been applied to Steklov-type spectral problems. In \cite{Gadylshin_Piatnitski_Chechkin}, the authors study a two-dimensional Steklov problem for the Laplace operator in a domain divided by a perforated portion with periodic microstructure, with the Steklov condition imposed on the lateral sides of the perforations. They construct and justify asymptotic expansions of the eigenvalues and a two-term formula for the eigenfunctions. In \cite{Donato_Monsurro_Raimondi_Staklov}, elliptic problems in domains with a rough, periodically oscillating boundary of vanishing amplitude are considered. For a Robin condition, the authors derive the homogenized problem and a corrector result, with limit problems depending on the oscillation height and the boundary condition, and they prove convergence of the eigenvalues and eigenspaces for the associated spectral and Steklov problems.

In all the works cited above, the density multiplying the eigenvalue is positive, so the operator is self-adjoint and positive in a weighted space, the eigenvalues increase to $+\infty$, and the min-max principle applies. When the density changes sign, this structure is lost: the weighted form is indefinite, and positive and negative eigenvalues accumulate at $+\infty$ and $-\infty$ and must be treated separately. The Dirichlet and Neumann problems for the Laplacian with an indefinite weight in a fixed domain were studied in \cite{BROWN_Lin_JMAA-1980}, and the linear and nonlinear eigenvalue problems for an elliptic operator with an indefinite weight in \cite{Hess_Kato_Comm.PDE}.

The homogenization of a Dirichlet spectral problem with a sign-changing weight and periodic oscillating coefficients in a fixed domain was considered in \cite{NaPaPi-ARMA2011}. The asymptotics of the positive and negative eigenvalues depend crucially on whether the average of the weight is positive, negative, or zero, and the authors constructed the asymptotics of the eigenpairs in all three cases. In \cite{PaPi-JDE-2011}, an indefinite spectral problem for a second-order elliptic operator was studied in a thin cylinder whose height is of order $\ve$ with a Neumann condition on the lateral boundary and a Dirichlet condition on the bases, with coefficients and weight locally periodic in the axial direction. The authors obtained the asymptotics of the positive spectrum for a positive local average, and of both the positive and negative spectrum for a zero local average, and obtained an effective one-dimensional spectral problem. In a specific case, for a negative local average, we studied the positive part of the spectrum in \cite{SA_AC_IP-JDE2026}, with a key assumption that the principal positive eigenvalue of the auxiliary spectral cell problem has a unique global minimum near zero. Using a factorization technique and two-scale convergence with a singular measure, we derived a limit one-dimensional problem, a harmonic oscillator on the real line, and proved the convergence of the spectrum.

The mean value of $\rho$ over the periodicity cell plays the same decisive role in our setting. If the mean is positive, the positive eigenvalues are expected to approximate those of an effective problem on the $(n-1)-$dimensional domain $\Omega$, while the negative eigenvalues escape to $-\infty$ as $\ve\rightarrow0$. If the mean is negative the roles of the two branches are exchanged. The critical case, in which the mean is zero, is the most delicate. The leading order averaged density vanishes, so the effective problem degenerates and the asymptotics are governed by finer information about the oscillations of $\rho$, with a different scaling of the eigenvalues.\\
The rest of this paper is organized as follows. In Section \ref{section_2}, we describe the thin domain. In Section \ref{section_3}, we formulate the spectral problem and some assumptions. In Section \ref{section_4}, we introduce the unfolding operator for a thin perforated domain and describe some useful properties of the operator in brief. In Section \ref{section_5}, we consider the boundary value problem corresponding to the spectral problem \eqref{orig-prob} and derive the effective coefficients by unfolding. The main result of this section is given by Theorem \ref{Theorem_limit problem}. In Section \ref{section_6}, we found the asymptotics of the positive eigenpairs when the average of the density function is positive. The main result of this section is given by Theorem \ref{main_theorem_section_6}. In Section \ref{section_7}, we derive the asymptotics of the positive eigenpairs when the average of the density function is negative. We factorize the original eigenfunction with the positive principle eigenfunction of an auxiliary spectral cell problem \eqref{eq: auxiliary_cell_problem}. The existence of the principle eigenfunction and its non-sign-changingness upto the boundary of the cell are discussed in Lemma \ref{lemma_Psi_positive_upto_boundary}. The main result of this section is given by Theorem \ref{main_theorem_section_7}. In Section \ref{section_8}, the asymptotics of both the positive and negative eigenpairs are derived when the average of the density function is zero. The effective spectral problem for both the positive and negative eigenpairs is given by the spectral problem of a single quadratic operator pencil. The main result of this section is given by Theorem \ref{main_theorem_section_8}. Replacing $\rho$ by $-\rho$, the negative eigenpairs for a negative (resp. positive) average are handled as in Section \ref{section_6} (resp. Section \ref{section_7}). Unlike most previous works on indefinite spectral problems, which rely on asymptotic expansions, we prove all convergence results using the unfolding method.

\section{Description of a thin perforated domain}\label{section_2}
Let $h_{-}$ and $h_{+}$ be $C^{2,\alpha}(\mathbb{R}^{n-1})$ positive functions that are $1$-periodic in each variables. We denote any $x\in \mathbb{R}^n$ as $x= (x',x_{n})$ with $x' \in \mathbb{R}^{n-1}$ and $x_n \in \mathbb{R}$. Define
$$\omega = \{ \xi \in \mathbb{R}^{n}: -h_{-}(\xi') < \xi_{n} < h_{+}(\xi'),~ 0< \xi_{i} <1,~ i= 1, \ldots, n-1\}.$$
Suppose $T_{0}$ is a finite family of closed domains of class $C^{2,\alpha}$ that are compactly contained in $\omega$ and do not intersect one another. Denote the perforated cell by $\omega_{0} = \omega \setminus T_{0}$ and $\partial\omega_{0} = S^{\pm}\cup G\cup\Gamma$,
where
\begin{align*}
    S^{\pm} = \{ y \in \omega: \, y_{n} = \pm h_{\pm}( y')\}, ~G = \partial T_{0}\cap \omega, ~ \Gamma = \partial \omega_{0} \setminus (S^{\pm} \cup G).
\end{align*}
Define
\begin{align*}
    T_{0}^{\ve} = \ve \cdot T_{0}~~\text{and} ~~T^{\ve} = \bigcup_{\textbf{k} \in \mathbb{Z}^{n-1} \times \{0\}} (T_{0}^{\ve} + \ve \textbf k),
\end{align*}
where $\ve$ is a small positive parameter.

Let $\Omega$ be a bounded domain in $\mathbb{R}^{n-1}$ and let $\partial \Omega \in C^{0,1}$.  We define a model thin domain $\Omega_{\ve} = Q_{\ve} \setminus T^{\ve}$, where 
\begin{align*}
    Q_{\ve} = \left\{ x= (x',x_{n}) \in \mathbb{R}^{n}: x' \in \Omega, -\ve h_{-}\left(\frac{x'}{\ve}\right) < x_{n} < \ve h_{+}\left( \frac{x'}{\ve} \right) \right\}.
\end{align*}
To avoid additional technical difficulties, we assume, without loss of generality, that $\partial T^{\ve}$ does not intersect $\partial \Omega$. We denote parts of the boundary of the domain $\Omega_{\ve}$ as follows:
\begin{align*}
    S_{\ve}^{\pm} = \left\{ x: x' \in \Omega, x_{n} = \pm \ve h_{\pm}\left( \frac{x'}{\ve}\right)\right\}, ~G_{\ve} = \partial T_{\ve} \cap Q_{\ve}, ~ \Gamma_{\ve} = \partial \Omega_{\ve} \setminus (S_{\ve}^{\pm} \cup G_{\ve}).
\end{align*}
A similar structure has been considered in \cite{Melnyk_Popov_BVP_thin-perforation}.
\section{Problem setup}\label{section_3}
\label{Sec setup}
In the domain $\Omega_{\ve}$, we consider the following spectral problem:
\begin{equation}
\label{orig-prob}
\left\{
\begin{array}{lcr}
-\Delta u_{\ve}(x)= \lambda_\ve \, \rho_\ve (x)\,  u_\ve(x), \quad \hfill x \in \Omega_\ve,
\\[2mm]
\nabla u_\ve(x) \cdot \nu = 0, \quad \hfill x \in G_{\ve}\cup S_{\ve}^{\pm},
\\[2mm]
u_\ve(x) = 0, \quad \hfill x\in \Gamma_{\ve}
\end{array}
\right.
\end{equation}
where $\rho_\ve (x)=\rho(x/\ve)$. We assume the following conditions on the density function $\rho$:
\begin{itemize}
    \item[$\bf(H1)$] The density function $\rho \in C^{0,\alpha}(\overline{\omega}_0)$, which is $1$-periodic in the first $n-1$ variables.
    \item[$\bf(H2)$] The function $\rho$ is sign changing. That is, the set $\{y \in \omega_0: \rho(y) \lessgtr 0\}$ has positive Lebesgue measure.
\end{itemize}
Let us define a Sobolev space $H^{1}(\Omega_{\ve}, \Gamma_{\ve})$ as
$$H^{1}(\Omega_{\ve}, \Gamma_{\ve}) = \{ u \in H^{1}(\Omega_{\ve}): u = 0 ~\text{on}~ \Gamma_{\ve}\}.$$
The weak formulation of \eqref{orig-prob} is: find $(u_{\ve},\lambda_{\ve}) \in (H^{1}(\Omega_{\ve}, \Gamma_{\ve})\setminus\{0\}, \mathbb{R})$ such that
\begin{align}\label{weakform_orig_prob}
    \int_{\Omega_{\ve}} \nabla u_{\ve} \cdot \nabla \varphi \, dx = \lambda_{\ve} \int_{\Omega_{\ve}} \rho\left( \frac{x}{\ve}\right) u_{\ve} \varphi \, dx,\, \forall~ \varphi \in H^{1}(\Omega_{\ve}, \Gamma_{\ve}).
\end{align}
 We recall the following result from \cite{NaPaPi-ARMA2011}. 
\begin{theorem}\label{Thm_Sp}
    Under the assumption $\bf(H1-H2)$, for each $\ve>0$ fixed, the spectral problem \eqref{orig-prob} has a discrete spectrum which consists of two sequences
          $$\begin{array}{cc}
             & 0< \lambda_{\ve}^{1,+} \le \lambda_{\ve}^{2,+} \le \ldots \lambda_{\ve}^{j,+} \le \ldots \rightarrow +\infty, \text{as}~ j \rightarrow \infty
             \\[2mm]
             & 0> \lambda_{\ve}^{1,-} \ge \lambda_{\ve}^{2,-} \ge \ldots \lambda_{\ve}^{j,-} \ge \ldots \rightarrow -\infty, \text{as}~ j \rightarrow \infty. 
        \end{array}$$
    
    The corresponding eigenfunctions $u_{\ve}^{j, \pm} \in H^{1}(\Omega_{\ve}, \Gamma_{\ve})$. 
\end{theorem}
Our aim is to explore the limit of the sequence $\lambda_{\ve}^{j,+}$ as $\ve \to 0$. We use the periodic unfolding technique for the analysis, which is briefed in the following section.
\section{A brief summary of the unfolding method}\label{section_4}
The convergence analysis is carried out by using the periodic unfolding operator, see \cite{book_unfolding,Arrieta_Villanueva_Nakasato-unflding-3D}. It is recalled for the convenience of the reader.

Let us introduce some notation to define the periodic unfolding operator.
\begin{align*}
    &\mathcal{E}_{\ve} = \{\mathbf{k} \in \mathbb{Z}^{n-1}: \ve {\bf k} + \ve (0,1)^{n-1} \subset \Omega \},\\
    &\hat{\Omega}_{\ve} = \mathrm{Int}\left\{\bigcup_{{\bf k} \in\mathcal{E}_{\ve}} \ve\left((\mathbf{k},0) + \overline{\omega_{0}}\right) \right\}, ~~~~~\hat{\Lambda}_{\ve} = \Omega_{\ve}\setminus\hat{\Omega}_{\ve},\\
    &I_{\ve} = \mathrm{Int}\left\{ \bigcup_{\mathbf{k} \in \mathcal{E}_{\ve}}\left(\ve \mathbf{k} + \ve (0,1)^{n-1}\right)\right\}, ~~ \Lambda_{\ve} = \Omega\setminus I_{\ve}.
\end{align*}

\begin{definition}\label{definition_unfolding}  Let $\phi$ be a Lebesgue measurable function on $\Omega_{\ve}$. The unfolding operator $T_{\ve}$ acting on $\phi$ is a function $T_\ve(\phi)$ defined on $\Omega \times \omega_0$ as
\begin{align*}
    T_{\ve}(\phi)(x',y) =\begin{cases} \phi\left( \ve \left[\frac{x'}{\ve} \right] + \ve y', \ve y_{n} \right), ~~~(x',y) \in I_{\ve} \times \omega_{0},\\
    0, ~~~~~~~~~~~~~~~~~~~~~~~~~~~~ (x',y) \in \Lambda_{\ve}\times\omega_{0},
    \end{cases}
\end{align*}
where $\left[\frac{x'}{\ve} \right] = \left(\left[\frac{x_{1}}{\ve} \right], \ldots, \left[\frac{x_{n-1}}{\ve} \right] \right)$, $[\cdot]$ represents the integral part. 
\end{definition}
The definition of the unfolding operator for a two-dimensional thin domain can be found in \cite{Arrieta_Nakasato_Pereira-JDE2021}.
We recall some basic properties of the periodic unfolding operator; proofs can be found in \cite{Arrieta_Nakasato_Pereira-JDE2021}.  
\begin{proposition} \label{prop_unfolding_properties}
    The unfolding operator satisfies the following properties:
    \begin{itemize}
        \item[$(1)$] $T_{\ve}$ is linear.
        
        \item[$(2)$] $T_{\ve}(\phi\,\psi) = T_{\ve}(\phi) T_{\ve}(\psi)$, for all $\phi, \psi$ Lebesgue measurable on $\Omega_{\ve}$.
        
       \item[$(3)$] Let $\varphi$ be a Lebesgue measurable function on $\omega_{0}$, extended periodically in the first $n-1$ variables. Then $\varphi_{\ve}(x) = \varphi \left( \frac{x}{\ve} \right)$ is measurable on $\Omega_{\ve}$ and,
        \begin{align*}
            T_{\ve}(\varphi_{\ve})(x',y) = \varphi(y), ~~\forall (x',y) \in I_{\ve} \times \omega_{0}. 
        \end{align*}
        Moreover, if $\varphi \in L^{2}(\omega_{0})$, then $\varphi_{\ve} \in L^{2}(\Omega_{\ve})$.
        
        \item[$(4)$] Let $\phi \in L^{1}(\Omega_{\ve})$. Then,
        \begin{align*}
            \int_{\Omega \times \omega_{0}} T_{\ve}(\phi)(x',y) \, dx' dy &= \frac{1}{\ve} \int_{\hat{\Omega}_{\ve}} \phi(x) \, dx\\
            &= \frac{1}{\ve}\int_{\Omega_{\ve}}\phi(x)\,dx - \frac{1}{\ve}\int_{\hat{\Lambda}_{\ve}}\phi(x)\,dx.
        \end{align*}
        
        \item[$(5)$] For all $\phi \in L^{2}(\Omega_{\ve})$, $T_{\ve}(\phi) \in L^{2}(\Omega \times \omega_{0})$. Moreover,
        \begin{align*}
            \|T_{\ve}(\phi)\|_{L^{2}( \Omega \times \omega_{0})}= \ve^{-1/2}\|\phi\|_{L^{2}(\hat{\Omega}_{\ve})} \le \ve^{-1/2} \|\phi\|_{L^{2}(\Omega_{\ve})}.
        \end{align*}
        
        \item[$(6)$] For all $\phi \in H^{1}(\Omega_{\ve})$,
        \begin{align*}
            \nabla_{y'}( T_{\ve}(\phi))= \ve T_{\ve}(\nabla_{x'} \phi(x)), ~~
            \nabla_{y_{n}} (T_{\ve}(\phi)) = \ve T_{\ve}(\nabla_{x_{n}} \phi(x)),
        \end{align*}
        where $\nabla_{y'}=(\frac{\partial}{\partial y_{1}}, \frac{\partial}{\partial y_{2}}, \ldots, \frac{\partial}{\partial y_{n-1}},0)$ and, $\nabla_{y_{n}}=(0,\ldots,0,\frac{\partial}{\partial y_{n}})$.
        
        \item[$(7)$] If $\phi \in H^{1}(\Omega_{\ve})$, then $T_{\ve}(\phi) \in L^{2}(\Omega, H^{1}(\omega_{0}))$. Moreover,
        \begin{align*}
            &\| \nabla_{y'}(T_{\ve}(\phi))\|_{L^{2}(\Omega \times \omega_{0})} \le \ve^{1/2} \| \nabla_{x'} \phi\|_{L^{2}(\Omega_{\ve})},\\
            &\|\nabla_{y_{n}} (T_{\ve}(\phi))\|_{L^{2}(\Omega \times \omega_{0})} \le \ve^{1/2} \|\nabla_{x_{n}} \phi\|_{L^{2}(\Omega_{\ve})}.
        \end{align*}
    \end{itemize}

\end{proposition}
The factor $1/\ve$ appears in the properties $(5)$ \& $(6)$ of Proposition \ref{prop_unfolding_properties}, due to the order of height. This motivates introducing the following rescaled Lebesgue measure on the thin domains.

We introduce the rescaled Lebesgue measure given by
 $$\tau_{\ve}(\mathcal{O}) = \frac{1}{\ve} |\mathcal{O}|, ~~\forall \mathcal{O} \subset \Omega_{\ve},$$
 where $|\mathcal{O}|$ represents the Lebesgue measure of $\mathcal{O}$.
 This scaling is widely considered in the literature on thin domains. As a matter of fact, from now on, we use the following rescaled norms in thin open sets 
 \begin{align*}
     &\left|\left|\left|
     \phi \right|\right|\right|_{L^{2}(\Omega_{\ve})} = \ve^{-1/2} \|\phi\|_{L^{2}(\Omega_{\ve})}, ~\forall \phi \in L^{2}(\Omega_{\ve}),\\
     &\left|\left|\left|\phi\right|\right|\right|_{H^{1}(\Omega_{\ve})} = \ve^{-1/2} \|\phi\|_{H^{1}(\Omega_{\ve})}, ~\forall \phi \in H^{1}(\Omega_{\ve}).
 \end{align*}
 In the context of completeness of the norms, we may denote $|||\phi|||_{L^{\infty}(\Omega_{\ve})} = \|\phi\|_{L^{\infty}(\Omega_{\ve})}$. Now, the property $(5)$ of Proposition \ref{prop_unfolding_properties} becomes
 $$\displaystyle\|T_{\ve}(\phi)\|_{L^{2}(\Omega \times \omega_{0})} \le \left|\left|\left| \phi\right|\right|\right|_{L^{2}(\Omega_{\ve})}.$$

An important condition of the unfolding method is given by the following definition, called the unfolding criterion for integrals (u.c.i.).

\begin{definition}\label{def_u.c.i.}
    A sequence $(\phi_{\ve})$ satisfies the unfolding criterion for integrals (u.c.i.) if, as $\ve\rightarrow0$
    \begin{align*}
        \frac{1}{\ve} \int_{\hat{\Lambda}_{\ve}} |\phi_{\ve}| \, dx \rightarrow 0,
    \end{align*}
    where $\hat{\Lambda}_{\ve} = \Omega_{\ve} \setminus \hat{\Omega}_{\ve}$.
   \end{definition}
\begin{proposition}\label{prop_uci_i}
    Let $(\phi_{\ve})$ be a sequence in $L^{2}(\Omega_{\ve})$ such that $|||\phi_{\ve}|||_{L^{2}(\Omega_{\ve})}$ is uniformly bounded. Then $\phi_{\ve}$ satisfies the u.c.i.  
\end{proposition}
\begin{proof}
The Lebesgue measure $|\Lambda_{\ve}|^{1/2}\rightarrow 0$ as $\ve\rightarrow 0$; the proof can be found in \cite{book_unfolding}, which is the same as the proof for the fixed domain. Because in the $n$th variable the height is fixed and in the first $n-1$ variables the periodic change is happening.
Therefore
\begin{align*}
    % \left|\frac{1}{\ve}\int_{\hat{\Lambda}_{\ve}}\phi_{\ve}\,dx\right|\le
     \frac{1}{\ve}\int_{\hat{\Lambda}_{\ve}}|\phi_{\ve}|\,dx
   &= \frac{1}{\ve}\int_{\Omega_{\ve}}|\phi_{\ve}|\chi_{\hat{\Lambda}_{\ve}}\,dx\\
   &\le \frac{1}{\ve}\|\phi_{\ve}\|_{L^{2}(\Omega_{\ve})} \left(\int_{\hat{\Lambda}_{\ve}}dx \right)^{1/2}\\
    % &\le\frac{1}{\ve}\|\phi_{\ve}\|_{L^{2}(\Omega_{\ve})}\|\chi_{\hat{\Lambda}_{\ve}}\|_{L^{2}(\Omega_{\ve})}\\
    &= |||\phi_{\ve}|||_{L^{2}(\Omega_{\ve})}\left(\frac{1}{\ve}\int_{\hat{\Lambda}_{\ve}}dx\right)^{1/2}\\
    &\le C\left(\frac{1}{\ve}\int_{\hat{\Lambda}_{\ve}}dx\right)^{1/2}\\
    % &=C \left(\frac{1}{\ve}\int_{\hat{\Lambda}_{\ve}}dx\right)^{1/2}\\
    % &\le C|\Lambda_{\ve}|^{1/2}\left(h_{+}\left(\frac{x'}{\ve}\right)+h_{-}\left(\frac{x'}{\ve}\right)\right)^{1/2}\\
    &\le C |\Lambda_{\ve}|^{1/2} (\max(h_{+}(y')+h_{-}(y')))^{1/2}\rightarrow 0,
\end{align*}
as $\ve \rightarrow 0$. 
\end{proof}

We define the following Lebesgue space, which is used in subsequent results. 
$$L^{2}_{\text{per}}(\omega_{0}) = \{ \phi\in L^{2}(\omega_{0}): ~\phi \text{ is $1$-periodic in the first $n-1$ variables}\}.$$

\begin{proposition}\label{prop_uci_ii}
    Let $(\phi_{\ve})$ be a sequence in $L^{2}(\Omega_{\ve})$ such that $|||\phi_{\ve}|||_{L^{2}(\Omega_{\ve})}$ is uniformly bounded and $(\psi_{\ve})$ be a sequence in $L^{2}(\Omega_{\ve})$ defined as 
    $\psi_{\ve}(x)= \psi\left(\frac{x}{\ve}\right),$
    where $\psi\in L^{2}_{\text{per}}(\omega_{0})$. Then $(\phi_{\ve}\psi_{\ve})$ satisfies u.c.i.
\end{proposition}
The proof of the above proposition is same as the proof of proposition  2.10 in \cite{Arrieta_Villanueva-Pesqueira-JMAA2017}.  We now recall an important result concerning the unfolding operator, whose proof can be found in \cite{Arrieta_Nakasato_Pereira-JDE2021}.
\begin{theorem}\label{strng_convrgnce_periodic_fnc}
    Let $f$ be a measurable function on $\omega_{0}$, which is $1$-periodic in the first $n-1$ variables and extended by periodicity to $\{(x',x_{n}) \in \mathbb{R}^{n}: x' \in \mathbb{R}^{n-1}, -h_{-}(x') < x_{n} < h_{+}(x')\}$ with holes removed, define the sequence $(f_{\ve})$ by $f_{\ve}(x) = f(\frac{x}{\ve})$
    a.e. for $\left\{(x',x_{n}) \in \mathbb{R}^{n}: x' \in \mathbb{R}^{n-1}, -\ve h_{-}(\frac{x'}{\ve}) < x_{n} < \ve h_{+}(\frac{x'}{\ve})\right\}$ with $\ve$-scaled holes removed. Then
    $$T_{\ve} f_{\ve} \rightarrow f~~\text{strongly in} ~L^{2}(\Omega; L^{2}_{\text{per}}(\omega_{0}))~~\text{as}~\ve \to 0.$$
\end{theorem}

 \begin{proposition} \label{prop_strong_conv_in_Omega}
     Let $\phi \in L^{2}(\Omega)$. Then considering $\phi$ as a function defined in $\Omega_{\ve}$, we have, as $\ve \to 0$
     \begin{align*}
         T_{\ve}\phi \rightarrow \phi ~\text{strongly in}~ L^{2}(\Omega \times \omega_{0}).
     \end{align*}
 \end{proposition}  
 \begin{proof} 
 Using the definition of unfolding \eqref{definition_unfolding} we can write
     $$T_{\ve}(\phi)(x',y) =\begin{cases}
      \phi(\ve [\frac{x'}{\ve}] + \ve y'),~~~
     (x',y) \in I_{\ve} \times \omega_{0},\\
     0, ~~~~~~~~~~~~~~~~~~~\,(x',y)\in \Lambda_{\ve}\times\omega_{0}.
     \end{cases}$$
    Now will find an estimate in $L^{2}$-norm to prove the strong convergence. 
     \begin{align*}
         \|T_{\ve} \phi\|^{2}_{L^{2}(\Omega \times \omega_{0})} &=  \int_{\Omega \times \omega_{0}} |\phi(\ve [\frac{x'}{\ve}] + \ve y')|^{2} \, dx' dy\\
         &= \displaystyle\int_{\bigcup_{\mathbf{k} \in \mathcal{E}_{\ve}}[\ve(0,1)^{n-1} + \ve \mathbf{k}]} \int_{\omega_{0}} |\phi(\ve \mathbf{k} + \ve y')|^{2} \,dx'dy\\
         &=  \sum_{\mathbf{k}\in \mathcal{E}_{\ve}} \ve^{n-1} \int_{\omega_{0}} |\phi(\ve \mathbf{k} + \ve y')|^{2} \, dy\\
         &=  \sum_{\mathbf{k}\in \mathcal{E}_{\ve}} \ve^{n-1} \int_{\ve(0,1)^{n-1} + \ve \mathbf{k}}|\phi(z')|^{2} \, \ve^{-n} \, dz, ~~[\text{using }z'=\ve \mathbf{k} + \ve y', z_{n}= \ve y_{n}]\\
         &= \frac{1}{\ve} \int_{\bigcup_{\mathbf{k}\in \mathcal{E}_{\ve}}[\ve\omega_{0} + \ve(\mathbf{k},0)]} |\phi(z')|^{2} \, dz\\
         &= \frac{1}{\ve} \int_{\hat{\Omega}_{\ve}} |\phi(z')|^{2} \, dz\\
         &\le \frac{1}{\ve} \int_{\Omega_{\ve}} |\phi(z')|^{2} \, dz\\
         &= \frac{1}{\ve} \ve \int_{\Omega} |\phi(z')|^{2}\,\Big(h_{+}(\frac{z'}{\ve}) + h_{-}(\frac{z'}{\ve}) \Big) \, dz'\\
         &\le \max \Big( h_{+}(\frac{z'}{\ve}) + h_{-}(\frac{z'}{\ve})\Big) \|\phi\|^{2}_{L^{2}(\Omega)} \le C \|\phi\|^{2}_{L^{2}(\Omega)}.
     \end{align*}
     That is
     \begin{align*}
         \|T_{\ve}(\phi)\|_{L^{2}(\Omega \times \omega_{0})} \le C \|\phi\|_{L^{2}(\Omega)},
     \end{align*}
 for some constant $C>0$ independent of $\ve.$ Suppose $\phi \in \mathcal{D}(\Omega)$, then by Lipschitz continuity of $\phi$,
     \begin{align*}
         |T_{\ve}(\phi)(x',y) - \phi(x')| &= \left|\phi\left(\ve\left[\frac{x'}{\ve}\right] + \ve y'\right) - \phi(x')\right|\\
         &\le C \left\|\left(\ve \left[\frac{x'}{\ve}\right] + y'\right) - \left(\ve\left[\frac{x'}{\ve}\right] + \ve\left\{\frac{x'}{\ve}\right\}\right)\right\|\\
         &= C \ve\left\|y' - \left\{ \frac{x'}{\ve}\right\}\right\|\le C \ve,
     \end{align*}
     where $\|\cdot\|$ denotes the Euclidean norm in $\mathbb{R}^{n-1}$. Therefore
     \begin{align*}
         \|T_{\ve}(\phi) - \phi\|_{L^{\infty}(\Omega \times \omega_{0})} &= \sup_{\substack{x'\in I_{\ve}\\ y\in \omega_{0}}} \left|\phi(\ve \left[\frac{x'}{\ve}\right] + \ve y') - \phi(x')\right|\le C \ve.
     \end{align*}
    Thus
     \begin{align*}
        \|T_{\ve}(\phi) - \phi\|_{L^{2}(\Omega \times \omega_{0})} \le \|T_{\ve}(\phi) - \phi\|_{L^{\infty}(\Omega \times \omega_{0})}\le C \ve \rightarrow 0, ~\text{as } \ve \rightarrow 0.
     \end{align*}
     By density of $D(\Omega)$ in $L^{2}(\Omega)$, $T_{\ve}(\phi) \rightarrow \phi$ strongly in $L^{2}(\Omega\times\omega_{0})$.
     
 \end{proof}

 \begin{proposition}\label{prop_strng_conv-in-Omega}
     Let $(\phi_{\ve})$ be a sequence in $L^{2}(\Omega)$, such that
         $\phi_{\ve} \rightarrow \phi ~~\text{strongly in}~ L^{2}(\Omega)$.
     Then 
         $T_{\ve}(\phi_{\ve}) \rightarrow \phi ~\text{strongly in}~ L^{2}(\Omega \times \omega_{0})$.
 \end{proposition}
 \begin{proof} 
The estimate from Proposition \ref{prop_strong_conv_in_Omega} gives
 \begin{align*}
     \|T_{\ve}(\phi_{\ve}) - \phi_{\ve}\|_{L^{2}(\Omega\times\omega_{0})} \le C  \ve.
 \end{align*}
The strong convergence $\phi_{\ve} \rightarrow \phi$ in $L^{2}(\Omega)$ ensures
 \begin{align*}
     \|T_{\ve}(\phi_{\ve}) - \phi\|_{L^{2}(\Omega\times\omega_{0})} &\le \|T_{\ve}(\phi_{\ve}) - \phi_{\ve}\|_{L^{2}(\Omega\times\omega_{0})} + \|\phi_{\ve} - \phi\|_{L^{2}(\Omega\times\omega_{0})}\\
     &\rightarrow 0, ~~~~\text{as } \ve\rightarrow 0.
 \end{align*}
That is
     \begin{align*}
         T_{\ve}(\phi_{\ve}) \rightarrow \phi ~\text{strongly in } L^{2}(\Omega \times \omega_{0}).
     \end{align*}
 \end{proof}

Now we will introduce a decomposition of functions $\phi \in H^{1}(\Omega_{\ve})$ where the geometry of the thin domain plays a crucial role. We write $\phi(x) = V(x') + \phi_{r}(x)$ where $V$ is defined as follows
\begin{align*}
    V(x') := \displaystyle\frac{1}{\ve \min(h_{+}(x') + h_{-}(x'))} \int_{\ve\underline{h}}^{\ve\overline{h}} \phi(x',x_{n}) \, dx_{n}, ~~\text{a.e.}~ x' \in \Omega,
\end{align*}
where $\underline{h}:= \max(-h_{-}(x'))$, and $\overline{h}:= \min(h_{+}(x'))$.
We set $\phi_{r}(x) \equiv \phi(x) - V(x')$.

\begin{remark}
    Taking $x'$ as a parameter 
    \begin{align*}
        &\left\| \phi(x',x_{n}) - \displaystyle\frac{1}{ \min(h_{+}(x') + h_{-}(x'))} \int_{\underline{h}}^{\overline{h}} \phi(x',x_{n}) \, dx_{n} \right\|_{L^{2}(\underline{h}, \overline{h})}\\
        &\le C \Big( \int_{\underline{h}}^{\overline{h}} |\frac{\partial \phi}{\partial x_{n}}(x',x_{n})|^{2} \, dx_{n} \Big)^{1/2}, \phi \in H^{1}(\omega_{0})
    \end{align*}
where $C$ is uniformly bounded with respect to $x'$.
\end{remark}

\begin{proposition}\label{prop_phi_ve-strong-conv-Omega-ve}
    Let $(\phi_{\ve})$ be a sequence in $H^{1}(\Omega_{\ve})$ such that, $\left|\left|\left| \phi_{\ve} \right|\right|\right|_{H^{1}(\Omega_{\ve})}$ is uniformly bounded and, define $V_{\ve}(x')$ by
    \begin{align}\label{formula-V_ve}
        V_{\ve}(x') := \displaystyle\frac{1}{\ve \min(h_{+}(x') + h_{-}(x'))} \int_{\ve\underline{h}}^{\ve\overline{h}} \phi_{\ve}(x',x_{n}) \, dx_{n}, ~~\text{a.e.}~ x' \in \Omega.
    \end{align}
    Then, there exists a function $\phi \in H^{1}(\Omega)$ such that, upto a subsequence,
    \begin{align*}
        &V_{\ve} \rightharpoonup \phi ~~\text{weakly in } H^{1}(\Omega) ~\text{and, strongly in } L^{2}(\Omega),\\[2mm]
        &T_{\ve} V_{\ve} \rightarrow \phi ~~\text{strongly in } L^{2}(\Omega \times \omega_{0}),\\[2mm]
        &\left|\left|\left| \phi_{\ve} - V_{\ve} \right|\right|\right|_{L^{2}(\Omega_{\ve})} \rightarrow 0,\\[2mm]
        &T_{\ve}(\phi_{\ve}) \rightharpoonup \phi ~~\text{weakly in } L^{2}(\Omega ; H^{1}(\omega_{0})),\\[2mm]
        &T_{\ve}(\phi_{\ve}) \rightarrow \phi ~~\text{strongly in } L^{2}(\Omega \times \omega_{0}).
    \end{align*}
\end{proposition}
\begin{proof}
$(i)$ First, we will estimate the function $V_{\ve}$. 
Suppose $\min ~(h_{+}(x') + h_{-}(x')) = 1/C$. As $\phi_{\ve} \in H^{1}(\Omega_{\ve})$, we have $V_{\ve} \in H^{1}(\Omega)$. The gradient of $V_{\ve}$ is
\begin{align*}
    \displaystyle \nabla_{x'} V_{\ve}(x') &= \frac{C}{\ve} \nabla_{x'} \int_{\ve\underline{h}}^{\ve\overline{h}} \phi_{\ve}(x',x_{n}) \, dx_{n}\\
    &= \frac{C}{\ve} \int_{\ve\underline{h}}^{\ve\overline{h}} \nabla_{x'} \phi_{\ve}(x',x_{n}) \, dx_{n}, ~~\text{a.e. } x' \in \Omega.
\end{align*}
Therefore
\begin{align*}
    \|V_{\ve}\|^{2}_{L^{2}(\Omega)} &= \int_{\Omega} \Big| \frac{C}{\ve} \int_{\ve\underline{h}}^{\ve\overline{h}} \phi_{\ve}(x',x_{n}) \, dx_{n}\Big|^{2} \, dx'\\
    &= \frac{C^{2}}{\ve^{2}} \int_{\Omega} \Big( \int_{\ve\underline{h}}^{\ve\overline{h}} \phi_{\ve}(x',x_{n}) \, dx_{n} \Big)^{2} \, dx'\\
    &\le \frac{C^{2}}{\ve^{2}} \int_{\Omega} \Big[ \Big( \int_{\ve\underline{h}}^{\ve\overline{h}} |\phi_{\ve}(x',x_{n})|^{2} \, dx_{n} \Big)^{1/2} \Big( \ve \min(h_{+}(y') + h_{-}(y')) \Big)^{1/2} \Big]^{2} \, dx'\\
    &= \frac{C}{\ve} \int_{\Omega} \int_{\ve\underline{h}}^{\ve\overline{h}} |\phi_{\ve}(x',x_{n})|^{2} \, dx'dx_{n}\\
    &\le \frac{C}{\ve} \int_{\Omega} \int_{-\ve h_{-}(x'/\ve)}^{\ve h_{+}(x'/\ve)} |\phi_{\ve}(x',x_{n})|^{2} \, dx = C \ve^{-1} \|\phi_{\ve}\|_{L^{2}(\Omega_{\ve})}^{2}
\end{align*}
That is by H\"older's inequality and using the definition of $C$, we have 
$$\|V_{\ve}\|_{L^{2}(\Omega)} \le C' \ve^{-1/2} \|\phi_{\ve}\|_{L^{2}(\Omega_{\ve})} = C' \left|\left|\left| \phi_{\ve} \right|\right|\right|_{L^{2}(\Omega_{\ve})}.$$
Similarly
\begin{align*}
    \|\nabla_{x'} V_{\ve}\|^{2}_{L^{2}(\Omega)} &= \int_{\Omega} \Big| \frac{C}{\ve} \int_{\ve\underline{h}}^{\ve\overline{h}} \nabla_{x'} \phi_{\ve}(x',x_{n}) \, dx_{n}\Big|^{2} \, dx'\\
    &= \frac{C^{2}}{\ve^{2}} \int_{\Omega} \Big( \int_{\ve\underline{h}}^{\ve\overline{h}}  \nabla_{x'} \phi_{\ve}(x',x_{n}) \, dx_{n} \Big)^{2} \, dx'\\
    &\le \frac{C^{2}}{\ve^{2}} \int_{\Omega} \Big[ \Big( \int_{\ve\underline{h}}^{\ve\overline{h}} 
    |\nabla_{x'} \phi_{\ve}(x',x_{n})|^{2} \, dx_{n} \Big)^{1/2} \Big( \ve \min(h_{+}(y') + h_{-}(y')) \Big)^{1/2} \Big]^{2} \, dx'\\
    &= \frac{C}{\ve} \int_{\Omega} \int_{\ve\underline{h}}^{\ve\overline{h}} |\nabla_{x'} \phi_{\ve}(x',x_{n})|^{2} \, dx'dx_{n}\\
    &\le \frac{C}{\ve} \int_{\Omega} \int_{-\ve h_{-}(x'/\ve)}^{\ve h_{+}(x'/\ve)} |\nabla_{x'} \phi_{\ve}(x',x_{n})|^{2} \, dx = C \ve^{-1} \|\nabla_{x'} \phi_{\ve}\|_{L^{2}(\Omega_{\ve})}^{2}.
\end{align*}
Thus, by H\"older's inequality, we have 
$$\|\nabla_{x'} V_{\ve}\|_{L^{2}(\Omega)} \le C' \ve^{-1/2} \|\nabla_{x'} \phi_{\ve}\|_{L^{2}(\Omega_{\ve})} = C' \left|\left|\left|\nabla_{x'} \phi_{\ve} \right|\right|\right|_{L^{2}(\Omega_{\ve})}.$$
Therefore, we have
$$\|V_{\ve}\|_{H^{1}(\Omega)} \le C' \left|\left|\left| \phi_{\ve} \right|\right|\right|_{H^{1}(\Omega_{\ve})} \le C,$$
where the constant $C$ is independent of $\ve$, as $\left|\left|\left| \phi_{\ve} \right|\right|\right|_{H^{1}(\Omega_{\ve})}$ is uniformly bounded. Then we can ensure that there exists a function $\phi \in H^{1}(\Omega)$ such that upto a subsequence
$$V_{\ve} \rightharpoonup \phi~~\text{weakly in}~~ H^{1}(\Omega)~\text{ and strongly  in}~ L^{2}(\Omega).$$
$(ii)$ As $V_{\ve} \rightarrow \phi$ strongly in $L^{2}(\Omega)$, using Proposition \ref{prop_strng_conv-in-Omega}, we can show that $T_{\ve}(V_{\ve}) \rightarrow \phi$ strongly in $L^{2}(\Omega \times \omega_{0})$.\\

\noindent
$(iii)$ 
\begin{align*}
    &\int_{\ve \underline{h}}^{\ve \overline{h}} |\phi^{r}_{\ve}|^{2} \, dx_{n}\\
    &~~=  \int_{\ve \underline{h}}^{\ve \overline{h}} \Big| \phi_{\ve}(x',x_{n}) - \frac{1}{\ve \min(h_{+}(x') + h_{-}(x'))}  \int_{\ve \underline{h}}^{\ve \overline{h}} \phi_{\ve}(x',x_{n}) \, dx_{n} \Big|^{2} \, dx_{n}\\
    &~~\le C \ve^{2}  \int_{\ve \underline{h}}^{\ve \overline{h}} |\frac{\partial \phi_{\ve}}{\partial x_{n}}(x',x_{n})|^{2} \, dx_{n}.
\end{align*}
Integrating both sides of the inequality over $\Omega$, we get
\begin{align*}
    \|\phi^{r}_{\ve}\|_{L^{2}(\Omega_{\ve})} = \|\phi_{\ve} - V_{\ve}\|_{L^{2}(\Omega_{\ve})} \le C \ve \left\|\frac{\partial \phi_{\ve}}{\partial x_{n}} \right\|_{L^{2}(\Omega_{\ve})}.
\end{align*}
Therefore, we can write
\begin{align*}
    \left|\left|\left| \phi^{r}_{\ve} \right|\right|\right|_{L^{2}(\Omega_{\ve})} = \left|\left|\left| \phi_{\ve} - V_{\ve} \right|\right|\right|_{L^{2}(\Omega_{\ve})} \le C \ve \left|\left|\left| \frac{\partial \phi_{\ve}}{\partial x_{n}}\right|\right|\right|_{L^{2}(\Omega_{\ve})}.
\end{align*}
As $\left|\left|\left| \phi_{\ve} \right|\right|\right|_{H^{1}(\Omega_{\ve})}$ is uniformly bounded, so is $\left|\left|\left| \frac{\partial \phi_{\ve}}{\partial x_{n}}\right|\right|\right|_{L^{2}(\Omega_{\ve})}$.\\
Therefore
\begin{align*}
    \left|\left|\left| \phi_{\ve} - V_{\ve} \right|\right|\right|_{L^{2}(\Omega_{\ve})} \rightarrow 0, ~~\text{as } \ve \rightarrow 0.
\end{align*}
As $V_{\ve} \rightarrow \phi$ strongly in $\left|\left|\left| \cdot \right|\right|\right|_{L^{2}(\Omega_{\ve})}$, we get
\begin{align*}
    \left|\left|\left| \phi_{\ve} - \phi \right|\right|\right|_{L^{2}(\Omega_{\ve})} \le \left|\left|\left| V_{\ve} - \phi_{\ve} \right|\right|\right|_{L^{2}(\Omega_{\ve})} + \left|\left|\left| V_{\ve} - \phi \right|\right|\right|_{L^{2}(\Omega_{\ve})} \rightarrow 0, ~\text{as } \ve \rightarrow 0.
\end{align*}
Therefore, using the triangle inequality
\begin{align*}
    \|T_{\ve}(\phi_{\ve}) - \phi\|_{L^{2}(\Omega\times\omega_{0})} &\le \|T_{\ve}(\phi_{\ve}) - T_{\ve}(\phi)\|_{L^{2}(\Omega\times\omega_{0})} + \|T_{\ve}(\phi) - \phi\|_{L^{2}(\Omega\times\omega_{0})}\\
    &= \left|\left|\left| \phi_{\ve} - \phi  \right|\right|\right|_{L^{2}(\Omega_{\ve})} + \|T_{\ve}(\phi) - \phi\|_{L^{2}(\Omega\times\omega_{0})} \rightarrow 0, ~~\text{as } \ve \rightarrow 0.
\end{align*}
We will estimate the gradients
\begin{align*}
    \|\nabla_{y'} T_{\ve}(\phi_{\ve})\|_{L^{2}(\Omega \times \omega_{0})} &= \ve^{1/2} \|T_{\ve}(\nabla_{x'} \phi_{\ve})\|_{L^{2}(\Omega \times \omega_{0})}\\
    &= \|\nabla_{x'} \phi_{\ve}\|_{L^{2}(\Omega_{\ve})} = \ve^{1/2} \left|\left|\left| \nabla_{x'} \phi_{\ve} \right|\right|\right|_{L^{2}(\Omega_{\ve})}.
\end{align*}
Similarly
\begin{align*}
    \|\nabla_{y_{n}} T_{\ve}(\phi_{\ve})\|_{L^{2}(\Omega \times \omega_{0})} &= \ve^{1/2} \|T_{\ve}(\nabla_{x_{n}} \phi_{\ve})\|_{L^{2}(\Omega \times \omega_{0})}\\
    &= \|\nabla_{x_{n}} \phi_{\ve}\|_{L^{2}(\Omega_{\ve})} = \ve^{1/2} \left|\left|\left| \nabla_{x_{n}} \phi_{\ve} \right|\right|\right|_{L^{2}(\Omega_{\ve})}
.\end{align*}
Therefore
\begin{align*}
    \|\nabla_{y} T_{\ve}(\phi_{\ve})\|_{L^{2}(\Omega \times \omega_{0})} &= \ve^{1/2} \|T_{\ve}(\nabla \phi_{\ve})\|_{L^{2}(\Omega \times \omega_{0})}\\
    &= \|\nabla \phi_{\ve}\|_{L^{2}(\Omega_{\ve})} = \ve^{1/2} \left|\left|\left| \nabla \phi_{\ve} \right|\right|\right|_{L^{2}(\Omega_{\ve})}.
\end{align*}
This implies $\nabla_{y} T_{\ve}(\phi_{\ve}) \rightarrow 0$ strongly in $L^{2}(\Omega \times \omega_{0})$.
Therefore, up to a subsequence
\begin{align*}
    T_{\ve}(\phi_{\ve}) \rightharpoonup \phi ~~\text{weakly in } L^{2}(\Omega ; H^{1}(\omega_{0})).
\end{align*}
\end{proof}
The following theorem plays an important role in passing to the limit in the weak formulation.
\begin{theorem}\label{bvp_grad_conv}
    Let $(\phi_{\ve})$ be a sequence in $ H^{1}(\Omega_{\ve})$ such that $\left|\left|\left| \phi_{\ve} \right|\right|\right|_{H^{1}(\Omega_{\ve})}$ is uniformly bounded. Then, there exist $\phi \in H^{1}(\Omega)$ and $\phi_{1} \in L^{2}(\Omega ; H^{1}_{\text{per}}(\omega_{0}))$ such that, upto a subsequence,
    \begin{align*}
        &T_{\ve}(\phi_{\ve}) \rightharpoonup \phi, ~~\text{weakly in } L^{2}(\Omega ; H^{1}(\omega_{0})),\\
        &T_{\ve}(\nabla_{x'} \phi_{\ve}) \rightharpoonup \nabla_{x'} \phi(x') + \nabla_{y'} \phi_{1}, ~~\text{weakly in } L^{2}(\Omega \times \omega_{0}),\\
        &T_{\ve}(\nabla_{x_{n}} \phi_{\ve}) \rightharpoonup \nabla_{y_{n}} \phi_{1}, ~~\text{weakly in } L^{2}(\Omega \times \omega_{0}).
    \end{align*}
\end{theorem}

\begin{proof}

The proof of the first part, that is convergence $T_{\ve}(\phi)$ follows from the  Proposition \ref{prop_phi_ve-strong-conv-Omega-ve}.\\
Define
\begin{align*}
    Z_{\ve}(x',y) \equiv \frac{1}{\ve}\left(T_{\ve}(\phi_{\ve})(x',y ) - \frac{1}{|\omega_{0}|}\int_{\omega_{0}}T_{\ve}(\phi_{\ve})(x',y)\, dy\right) - y'^{c}\cdot\nabla_{x'}\phi(x') ~\text{in } \Omega\times\omega_{0},
\end{align*}
 where 
$$y'^{c} = y' - \frac{1}{|\omega_{0}|}\int_{\omega_{0}}y'\,dy.$$
Mean value of $Z_{\ve}$ in $\omega_{0}$ is
\begin{align*}
    \mathcal{M}_{\omega_{0}}(Z_{\ve}) &= \frac{1}{|\omega_{0}|}\int_{\omega_{0}}Z_{\ve}(x',y)\, dy\\
    &= \frac{1}{\ve}\left(\frac{1}{|\omega_{0}|}\int_{\omega_{0}}T_{\ve}(\phi_{\ve})(x',y)\,dy - \frac{1}{|\omega_{0}|}\int_{\omega_{0}}T_{\ve}(\phi_{\ve})(x',y)\,dy\right)\\
    &~~~~- \left(\frac{1}{|\omega_{0}|}\int_{\omega_{0}}y'^{c}\,dy\right) \, \cdot \nabla_{x'}\phi(x')=0.
\end{align*}
The gradient of $Z_{\ve}$ is
\begin{align*}
    \nabla_{y}Z_{\ve}(x',y) &= T_{\ve}(\nabla_{x}\phi_{\ve}) - \nabla_{y}(y'^{c}\cdot\nabla_{x'}\phi(x'))\\
   & =  T_{\ve}(\nabla_{x}\phi_{\ve}) - \nabla_{y}\left(\sum_{i=1}^{n-1}y_{i}\frac{\partial \phi(x')}{\partial x_{i}}\right)\\
   &=  T_{\ve}(\nabla_{x}\phi_{\ve}) - \nabla_{x'}\phi(x').
    \end{align*}
    Therefore
\begin{align*}
    \|\nabla_{y}Z_{\ve}\|_{L^{2}(\Omega\times\omega_{0})} &= \|T_{\ve}(\nabla_{x}\phi_{\ve}) - \nabla_{x'}\phi\|_{L^{2}(\Omega\times\omega_{0})} \\
    &\le |||\nabla\phi_{\ve}|||_{L^{2}(\Omega_{\ve})} + \|\nabla_{x'}\phi\|_{L^{2}(\Omega\times\omega_{0})}\\
    &\le C.
\end{align*}
Then applying Poincar\'e -Wirtinger inequality in variable $y$ to the function $Z_{\ve}$, i.e.,
\begin{align*}
    y\mapsto Z_{\ve}(x',y), ~~\phi \in H^{1}(\omega_{0}),
\end{align*}
we get
\begin{align*}
    \|Z_{\ve} - \mathcal{M}_{\omega_{0}}(Z_{\ve})\|_{L^{2}(\Omega\times\omega_{0})}
   &=\|Z_{\ve}\|_{L^{2}(\Omega\times\omega_{0})}\\
   &\le C \|\nabla_{y}Z_{\ve}\|_{L^{2}(\Omega\times\omega_{0})}\\
   &=C \|T_{\ve}(\nabla \phi_{\ve}) - \nabla_{x'}\phi\|_{L^{2}(\Omega\times\omega_{0})}\\
   &\le C |||\nabla \phi_{\ve}|||_{L^{2}(\Omega_{\ve})} + C \|\nabla_{x'}\phi\|_{L^{2}(\Omega\times\omega_{0})}\\
   &\le C.
   \end{align*}
Therefore, $\|Z_{\ve}\|_{L^{2}(\Omega;H^{1}_{\text{per}}(\omega_{0}))}\le C$, where $C$ is an arbitrary constant independent of $\ve$. Then there exists $\phi_{1}(x',y)\in L^{2}(\Omega;H^{1}_{\text{per}}(\omega_{0}))$ such that upto a subsequence
\begin{align*}
    &Z_{\ve}\rightharpoonup \phi_{1}(x',y), ~~\text{weakly in }L^{2}(\Omega\times\omega_{0}),\\
    &\nabla_{y}Z_{\ve}\rightharpoonup \nabla_{y}\phi_{1}(x',y), ~~\text{weakly in } L^{2}(\Omega\times\omega_{0}).
\end{align*}
That is 
\begin{align*}
    &\frac{1}{\ve}\left(T_{\ve}(\phi_{\ve})(x',y ) - \frac{1}{|\omega_{0}|}\int_{\omega_{0}}T_{\ve}(\phi_{\ve})(x',y)\, dy\right)  \rightharpoonup y'^{c}\cdot\nabla_{x'}\phi(x') + \phi_{1}(x',y), ~~\text{weakly in } L^{2}(\Omega\times\omega_{0}),
\end{align*}
and
\begin{align*}
    T_{\ve}(\nabla\phi_{\ve}) \rightharpoonup \nabla_{x'}\phi(x') + \nabla_{y}\phi_{1}(x',y), ~~\text{weakly in } L^{2}(\Omega\times\omega_{0}).
    \end{align*}
\end{proof}
To gain further insight into the limiting coefficients of the spectral problem, we introduce an associated boundary value problem and derive the corresponding limit equation in the following section.
\section{Homogenization of a boundary value problem}\label{section_5}
Given $f_{\ve} \in L^{2}(\Omega_{\ve})$, let us consider the following boundary value problem:
\begin{equation}
\label{bvp_spectral_problem}
\left\{
\begin{aligned}
&-\Delta u_{\varepsilon} = f_{\varepsilon}, && x \in \Omega_{\varepsilon}, \\
&\nabla u_{\varepsilon} \cdot \nu = 0, && x \in G_{\varepsilon} \cup S_{\varepsilon}^{\pm}, \\
&u_{\varepsilon} = 0, && x \in \Gamma_{\varepsilon}.
\end{aligned}
\right.
\end{equation}
The weak formulation of \eqref{bvp_spectral_problem} is: find $u_{\ve} \in H^{1}(\Omega_{\ve}, \Gamma_{\ve})$ such that
\begin{align}
\label{eq:weak formulation_bvp}
    \int_{\Omega_{\ve}}\nabla u_{\ve} \cdot\nabla \phi\, dx = \int_{\Omega_{\ve}}f_{\ve}\phi\,dx, ~\forall \phi \in H^{1}(\Omega_{\ve}, \Gamma_{\ve}).
\end{align}
By the Poincar\'e inequality, $\|\phi\|_{H^{1}(\Omega_{\ve}, \Gamma_{\ve})} = \|\nabla \phi \|_{L^{2}(\Omega_{\ve})}$ defines an equivalent norm on the space $H^{1}(\Omega_{\ve},\Gamma_{\ve})$. The existence of a unique solution of \eqref{bvp_spectral_problem} in $H^{1}(\Omega_{\ve},\Gamma_{\ve})$ is guaranteed by the Lax-Milgram lemma. Moreover, the following proposition establishes an {\it a~priori} estimate for this solution (see \cite{Donato_Cioranescu_Homogenization_book}). 

\begin{proposition}\label{Theorem apriori estimates}
Let $u_{\ve}$ be the weak solution of \eqref{bvp_spectral_problem},
    where $f_{\ve}$ satisfies 
    \begin{align*}
        ||| f_{\ve} |||_{L^{2}(\Omega_{\ve})} \le C_0
    \end{align*}
    for some positive constant $C_0$ independent of $\ve$. Then there exist positive constants $C_1$ and $C_2$, independent of $\ve$, such that 
    \begin{align}\label{bvp-apriori}
        \left|\left|\left| u_{\ve} \right|\right|\right|_{L^{2}(\Omega_{\ve})} \le C_1, ~~ \left|\left|\left| u_{\ve} \right|\right|\right|_{H^{1}(\Omega_{\ve})} \le C_2.
    \end{align}
\end{proposition}
\begin{proof}
By choosing $\phi= u_{\ve}$ in \eqref{eq:weak formulation_bvp} and applying H\"older's inequality, we obtain
\begin{align*}
    \|\nabla u_{\ve}\|_{L^{2}(\Omega_{\ve})}^{2} = \int_{\Omega_{\ve}}f_{\ve}u_{\ve}\,dx \le \|f_{\ve}\|_{L^{2}(\Omega_{\ve})}\|u_{\ve}\|_{L^{2}(\Omega_{\ve})}.
\end{align*}
This implies,
\begin{align*}
    \|\nabla u_{\ve}\|_{L^{2}(\Omega_{\ve})}\le C \|f_{\ve}\|_{L^{2}(\Omega_{\ve})},
\end{align*}
where $C>0$ denotes the Poincar\'e constant, which is independent of $\ve$.
Now, multiplying both sides of the obtained estimate by $\ve^{-1/2}$, we get an estimate in terms of the $|||\cdot|||$ norm. That is,
\begin{align*}
    |||\nabla u_{\ve}|||_{L^{2}(\Omega_{\ve})}\le C |||f_{\ve}|||_{L^{2}(\Omega_{\ve})}\le C C_{0}.
\end{align*}
Applying Poincar\'e's inequality, we obtain
\begin{align*}
    |||u_{\ve}|||_{L^{2}(\Omega_{\ve})}\le C_1 ~~\&~~ ||| u_{\ve}|||_{H^{1}(\Omega_{\ve})}\le C_2,
\end{align*}
where $C_1$ and $C_2$ are constants independent of $\ve$.
\end{proof}
The next theorem presents the homogenization result for the boundary value problem \eqref{bvp_spectral_problem} within the framework of the unfolding operator defined in \ref{definition_unfolding}.
\begin{theorem}\label{Theorem_limit problem}
    Let $u_{\ve}$ be the weak solution of \eqref{bvp_spectral_problem},
    where $f_{\ve}$ satisfies 
    \begin{align*}
        ||| f_{\ve} |||_{L^{2}(\Omega_{\ve})} \le C_0
    \end{align*}
    for some positive constant $C_0$ independent of $\ve$. Then there exists $\hat{f}\in L^{2}(\Omega\times\omega_{0})$ such that
    \begin{align*}
        T_{\ve}(f_{\ve}) \rightharpoonup \hat{f} ~~\text{weakly in } L^{2}(\Omega \times \omega_{0}).
    \end{align*}
    Furthermore, there exists $(u,u_{1}) \in H^{1}(\Omega) \times L^{2}(\Omega ; H^{1}_{\text{per}}(\omega_{0}))$ such that
    \begin{align} \label{bvp_grad_limit}
        \begin{cases}
            &T_{\ve}(u_{\ve}) \rightharpoonup u ~~\text{weakly in } L^{2}(\Omega ; H^{1}_{\text{per}}(\omega_{0})),\\
            &T_{\ve}(\nabla_{x'} u_{\ve}) \rightharpoonup \nabla_{x'} u + \nabla_{y'} u_{1} ~~\text{weakly in } L^{2}(\Omega\times\omega_{0}),\\
            &T_{\ve}(\nabla_{x_{n}} u_{\ve}) \rightharpoonup \nabla_{y_{n}} u_{1} ~~\text{weakly in } L^{2}(\Omega\times\omega_{0}), 
        \end{cases}
    \end{align}
 where $u \in H^{1}_{0}(\Omega)$ is the weak solution of the problem
 \begin{align*}
     \int_{\Omega} q_{0} \nabla_{x'} u \cdot \nabla_{x'} \phi \, dx' = \int_{\Omega} \Big( \frac{1}{|\omega_{0}|}\int_{\omega_{0}
     } \hat{f}(x',y) \, dy \Big) \phi \, dx',~~\forall~\phi \in H^{1}_{0}(\Omega)
 \end{align*}
 with
 \begin{align*}
     &q_{0} = \frac{1}{|\omega_{0}|} \int_{\omega_{0}} \nabla_{y'} (y - \chi) \, dy,
 \end{align*}
and $\chi \in (H_{\text{per}}^{1}(\omega_{0}))^{n}$ is the solution of the problem
\begin{align*}
    \int_{\omega_{0}} \nabla_{y} \chi \cdot \nabla_{y} \phi \, dy = \int_{\omega_{0}} \nabla_{y'} \phi \, dy ~~\forall~\phi \in H^{1}_{\text{per}}(\omega_{0}),
\end{align*}
where $\nabla_{y}\chi(y)=(\nabla_{y}\chi_{1}(y), \ldots, \nabla_{y}\chi_{n}(y))_{n \times n}$.
\end{theorem}
\begin{proof}
By applying Proposition \ref{prop_unfolding_properties}, property (6), we get  
    \begin{align*}
        \|T_{\ve}(f_{\ve})\|_{L^{2}(\Omega \times \omega_{0})} \le |||f_{\ve}|||_{L^{2}(\Omega_{\ve})}\le C_{0}.
    \end{align*}
Invoking the Rellich-Kondrachov compactness theorem, we extract a subsequence such that $T_{\ve}(f_{\ve}) \rightharpoonup \hat{f}$ weakly in $L^{2}(\Omega \times \omega_{0})$ for some $\hat{f} \in L^{2}(\Omega \times \omega_{0})$.

\noindent
Applying unfolding operator in the weak formulation \eqref{eq:weak formulation_bvp}, we get
\begin{align}
\label{Weak formulation u.c.i. bvp}
    \int_{\Omega \times \omega_{0}} T_{\ve}(\nabla u_{\ve}) \cdot T_{\ve}(\nabla \phi)\, dx' dy + \frac{1}{\ve}\int_{\hat{\Lambda}_{\ve}} \nabla u_{\ve}\cdot\nabla \phi\, dx \nonumber \\ = \int_{\Omega \times \omega_{0}}T_{\ve}(f_{\ve})\, T_{\ve}(\phi)\, dx' dy  + \frac{1}{\ve}\int_{\hat{\Lambda}_{\ve}} f_{\ve}\phi\, dx.
\end{align}
By the estimate \eqref{bvp-apriori}, we derive $||| u_{\ve}|||_{H^{1}(\Omega_{\ve})}\le C$, where the constant $C$ does not depend on $\epsilon$.  By using the Theorem \ref{bvp_grad_conv}, we get a limit pair $(u,u_{1}) \in H^{1}(\Omega) \times L^{2}(\Omega ; H^{1}_{\text{per}}(\omega_{0}))$ that satisfies the convergences in \eqref{bvp_grad_limit} up to a subsequence.

Since $\Omega_{\ve}$ degenerates to $\Omega$, we select the test function $\varphi$ from $H_{0}^{1}(\Omega)$. According to Proposition \ref{prop_strong_conv_in_Omega}, this leads to the following strong convergences in $L^{2}(\Omega \times \omega_{0})$ as $\epsilon \to 0$;
\begin{align*}
\begin{cases}
   & T_{\ve}(\varphi) \rightarrow \varphi ~~~\text{strongly in } L^{2}(\Omega \times \omega_{0}),\\
    &T_{\ve}(\nabla_{x'}\varphi) \rightarrow \nabla_{x'}\varphi ~~~\text{strongly in } L^{2}(\Omega \times \omega_{0})^{n}.
    \end{cases}
\end{align*}
Applying Proposition \ref{prop_uci_i} and Theorem \ref{bvp_grad_conv} in \eqref{Weak formulation u.c.i. bvp} yields, as $\ve \rightarrow 0$, 
\begin{align*}
    \int_{\Omega \times \omega_{0}} (\nabla_{x'}u + \nabla_{y}u_{1}) \cdot \nabla_{x'} \varphi\, dx' dy = \int_{\Omega \times \omega_{0}} \hat{f}\, \varphi\, dx' dy,
\end{align*}
for all $\varphi\in H^{1}_0(\Omega)$. 

Notice that $\nabla_{x'}\phi \cdot \nabla_{y}u_{1} = \nabla_{x'}\phi\cdot(\nabla_{y'}u_{1} + \nabla_{y_{n}}u_{1}) = \nabla_{x'}\phi\cdot \nabla_{y'}u_{1}$, since $\nabla_{x'}\phi \cdot \nabla_{y_{n}}u_{1} = (0,0, \ldots,0)$. This implies
\begin{align}
    \label{limit_problem_test function_Omega}
    \int_{\Omega \times \omega_{0}} (\nabla_{x'}u + \nabla_{y'}u_{1}) \cdot \nabla_{x'} \varphi\, dx'dy = \int_{\Omega \times \omega_{0}} \hat{f}\, \varphi\, dx'dy.
\end{align}
In order to capture the fast-scale behavior, we introduce the oscillating test functions.\\[2mm] 
\noindent
\textit{Step 1:} {Oscillating test function.}\\

For $\phi \in C_{c}^{\infty}(\Omega),~\psi \in H^{1}_{\text{per}}(\omega_{0})$, define the oscillating test function $v_{\ve}(x)$ as
$$v_{\ve}(x) = \ve \phi(x')\psi\left(\frac{x}{\ve}\right).$$
The derivatives of the test function are given by
\begin{align*}
    &\nabla_{x'}v_{\ve} 
    = \ve \nabla_{x'} 
    \phi(x')\psi\left(\frac{x}{\ve}\right) + \phi(x')\nabla_{y'}\psi(y)\big|_{y=\frac{x}{\ve}},\\
    &\nabla_{x_{n}}v_{\ve} 
    = \phi(x') \nabla_{y_{n}}\psi(y)\big|_{y=\frac{x}{\ve}}.
\end{align*}
Now, applying the definition of the unfolding operator \ref{definition_unfolding} to $v_{\ve},\nabla_{x'}v_{\ve}$, and $\nabla_{x_{n}}v_{\ve}$, we obtain
\begin{align*}
    &T_{\ve}(v_{\ve}) 
    = \ve \phi\left(\ve\left[\frac{x'}{\ve}\right] + \ve y'\right) \psi(y' , y_{n}),\\
    &T_{\ve}(\nabla_{x'}v_{\ve}) = \ve (\nabla_{x'} \phi)\left(\ve \left[\frac{x'}{\ve}\right]+ \ve y'\right)\psi(y) + \phi\left(\ve \left[\frac{x'}{\ve}\right]+ \ve y'\right) \nabla_{y'}\psi(y),\\
    &T_{\ve}(\nabla_{x_{n}} v_{\ve}) = \phi\left(\ve \left[\frac{x'}{\ve}\right]+ \ve y'\right)\nabla_{y_{n}}\psi(y).
\end{align*}
The properties of the unfolding operator and Proposition \ref{prop_unfolding_properties} yield
\begin{align*}
    \begin{cases}
        &T_{\ve}(v_{\ve}) \rightarrow 0, ~~\text{strongly in } L^{2}(\Omega \times \omega_{0}),\\
        &T_{\ve}(\nabla_{x'}v_{\ve}) \rightarrow \phi \nabla_{y'}\psi, ~~\text{strongly in }  L^{2}(\Omega \times \omega_{0})^{n},\\
        &T_{\ve}(\nabla_{x_{n}}v_{\ve}) = \phi\nabla_{y_{n}}\psi, ~~\text{strongly in }  L^{2}(\Omega \times \omega_{0})^{n}.
    \end{cases}
\end{align*}
Taking $v_{\ve}$ as a test function in \eqref{eq:weak formulation_bvp} and applying property $(5)$ of Proposition \ref{prop_unfolding_properties} to both sides, we get
\begin{align*}
    &\int_{\Omega \times \omega_{0}}T_{\ve}(\nabla u_{\ve}) \cdot T_{\ve}(\nabla v_{\ve}) \, dx' dy + \frac{1}{\ve}\int_{\hat{\Lambda}_{\ve}}\nabla u_{\ve}\cdot\nabla v_{\ve}\, dx \\
    &~~~~~~~~~~~= \int_{\Omega \times \omega_{0}} T_{\ve}(f_{\ve})\, T_{\ve}(v_{\ve})\, dx' dy + \frac{1}{\ve}\int_{\hat{\Lambda}_{\ve}}f_{\ve}v_{\ve}\,dx.
\end{align*}
Passing to the limit $\ve \rightarrow 0$ in the above identity, and using the u.c.i., we obtain
\begin{align}\label{limit_osc_test_function}
    \int_{\Omega\times\omega_{0}}(\nabla_{x'} u + \nabla_{y} u_{1}) \cdot \phi\nabla_{y}\psi \, dx'dy = 0,\,\forall ~\phi \in C_{c}^{\infty}(\Omega),~\psi \in H^{1}_{\text{per}}(\omega_{0}).
\end{align}

As $C_{c}^{\infty}(\Omega) \times H^{1}_{\text{per}}(\omega_{0})$ is dense in $L^{2}(\Omega;H^{1}_{\text{per}}(\omega_{0}))$, we get from \eqref{limit_osc_test_function}
\begin{align}\label{limit_problem_oscillating test function}
    \int_{\Omega\times\omega_{0}}(\nabla_{x'}u + \nabla_{y}u_{1})\cdot \nabla_{y}\Phi \, dx'dy = 0,\, \forall\,  \Phi \in L^{2}(\Omega;H^{1}_{\text{per}}(\omega_{0})).
\end{align}
Now adding the equations \eqref{limit_problem_test function_Omega} and \eqref{limit_problem_oscillating test function}, we arrive at
\begin{align}
\label{added_limit problems}
    \int_{\Omega \times \omega_{0}}(\nabla_{x'}u + \nabla_{y}u_{1})\cdot (\nabla_{x'}\varphi + \nabla_{y}\Phi) \, dx' dy = \int_{\Omega \times \omega_{0}}\hat{f}\, \varphi \, dx' dy,
\end{align}
for all $\varphi \in H_{0}^{1}(\Omega)$ and $\Phi \in L^{2}(\Omega; H^{1}_{\text{per}}(\omega_{0}))$.\\

Taking $u_{1}(x',y) = \chi(y)\cdot\nabla_{x'}u$, where $\chi: \omega_{0}\rightarrow\mathbb{R}^{n}$ are $1$-periodic in $y'$. The gradient of $u_{1}(x',y)$ will be $\nabla_{y}u_{1}(x',y)= \nabla_{y}\chi\nabla_{x'}u$. 

\noindent
Inserting the value of $u_{1}$ in \eqref{added_limit problems} we obtain
\begin{align}\label{limit_bvp_sum}
    &\int_{\Omega \times \omega_{0}}(\nabla_{x'}u + \nabla_{y'}\chi(y)\nabla_{x'}u)\cdot (\nabla_{x'}\varphi + \nabla_{y'}\Phi) \, dx' dy\nonumber\\
    &~~~~ - \int_{\Omega \times \omega_{0}}\nabla_{y_{n}}\chi(y)\nabla_{x'}u\cdot \nabla_{y_{n}}\Phi \, dx' dy = \int_{\Omega \times \omega_{0}}\hat{f}\, \varphi \, dx' dy.
\end{align}
That can be rewritten as
\begin{align}
\label{weak formulation_limit problem_bvp}
    &\int_{\Omega}\left(\int_{\omega_{0}}(I_{n} + \nabla_{y'}\chi(y))\, dy\right)\nabla_{x'}u \cdot \nabla_{x'}\varphi \, dx' = \int_{\Omega}\left(\int_{\omega_{0}} \hat{f}\, dy \right) \varphi \, dx', \\
     &~~\text{for all } \varphi \in H^{1}(\Omega).\nonumber
\end{align}

As $u$ is a unique solution of the limit problem \eqref{weak formulation_limit problem_bvp} and $u \neq 0$, the cell problem for $\chi(y)$ is given by
\begin{align}
\label{eq:chi_corrector}
    \int_{\Omega}\left(\int_{\omega_{0}} \nabla_{y'}\chi(y) \cdot
     \nabla_{y'}\Phi \, dy\right) \nabla_{x'}u \, dx' = -\int_{\Omega}\left( \int_{\omega_{0}}\nabla_{y_{n}} \chi(y) \cdot \nabla_{y_{n}}\Phi \, dy\right) \nabla_{x'}u \, dx',
\end{align}

where $\chi(y)$ is $1$-periodic in the first $n-1$ variables.

The equations of $\chi$ follow from the above identity \eqref{eq:chi_corrector}
\begin{align*}
&\begin{cases}
    &-\Delta_{y}\chi_{i}(y)= 0, \quad \text{in } \omega_{0},\\
    &\nabla_{y}\chi_{i}\cdot\nu = \nu_{i} , \quad \text{on } G\cup S^{\pm},\\
    &y'\mapsto \chi_{i}(y) \text{ is } 1-\text{periodic}, ~i=1,\ldots,n-1,
   \end{cases}\\ 
&\text{and,}\\
&\begin{cases}
    &-\Delta_{y}\chi_{n}(y)= 0, \quad \text{in } \omega_{0},\\
    &\nabla_{y}\chi_{n}\cdot\nu = 0, \quad \text{on } G\cup S^{\pm},\\
    &y'\mapsto \chi_{n}(y) \text{ is } 1-\text{periodic}.
   \end{cases}.
\end{align*}
The weak formulation \eqref{weak formulation_limit problem_bvp} of the limit problem for equation \eqref{bvp_spectral_problem} can be written as
\begin{align}
\label{weak formulation_effective matrix_limit problem_bvp}
    \int_{\Omega}q_{0}\nabla_{x'}u\cdot \nabla_{x'}\varphi \, dx' = \int_{\Omega}\left( \frac{1}{|\omega_{0}|}\int
    _{\omega_{0}} \hat{f}(x',y)\, dy\right) \varphi \, dx',
\end{align}
where $q_{0} = \frac{1}{|\omega_{0}|} \int_{\omega_{0}}\nabla_{y'}(y + \chi(y)) \, dy$.
\end{proof}
Now, we will start the analysis of the spectral problems. 
\section{The positive part of the spectrum when $\langle \rho \rangle > 0.$}\label{section_6}

In this section, we analyze the asymptotic behavior of the spectrum of the problem \eqref{orig-prob} under the assumption that the average of the density function is positive, namely,  $\langle\rho\rangle = \frac{1}{|\omega_0|}\int_{\omega_0} \rho ~dy >0$. 
For the indefinite-weight eigenvalue problem \eqref{orig-prob}, the first positive eigenvalue is given by (see \cite{BROWN_Lin_JMAA-1980})
 \begin{align*}
 \lambda_{\ve}^{1,+} = \displaystyle
 \min\left\{\frac{\int_{\Omega_{\ve}} |\nabla u_{\ve}|^{2} \, dx}{\int_{\Omega_{\ve}} \rho_{\ve} u_{\ve}^{2} \, dx}: u_\ve \in H^{1}(\Omega_{\ve}, \Gamma_{\ve}), \int_{\Omega_{\ve}}\rho_{\ve}u_{\ve}^{2}\,dx>0\right\}.
 \end{align*}
Then, there exists $u_{\ve}\in H^{1}(\Omega_{\ve},\Gamma_{\ve})$ such that
 \begin{align*}
  \lambda_{\ve}^{1,+} = \frac{\int_{\Omega_{\ve}} |\nabla u_{\ve}|^{2} \, dx}{\int_{\Omega_{\ve}} \rho_{\ve} u_{\ve}^{2} \, dx}.
 \end{align*}
 Using H\"older's inequality and Poincar\'e's inequality, we obtain
 \begin{align*}
  \lambda_{\ve}^{1,+} \geq \frac{\int_{\Omega_{\ve}} |\nabla u_{\ve}|^{2} \, dx}{\| \rho \|_{L^{\infty}(\omega_{0})} \int_{\Omega_{\ve}} |u_{\ve}|^{2} \, dx} \ge \frac{1}{c_p\|\rho\|_{L^{\infty}(\omega_{0})}} \geq C_0>0
 \end{align*}
 for some positive constant $C_0$ independent of $\ve$. Note that here the Poincar\'e constant $c_p$ has been chosen independent of $\ve$. As in Theorem \ref{Thm_Sp}, the sequence of eigenvalues $\{ \lambda_{\ve}^{j, \pm} \}$ satisfy the following relation
 \begin{align*}
     \begin{array}{ll}
          0< c_{0} \le \lambda_{\ve}^{1,+} \le \lambda_{\ve}^{2,+} \le \ldots \le \lambda_{\ve}^{j,+} \le \ldots +\infty, ~~\text{as } j \rightarrow \infty, & \\[2mm]
         0> \lambda_{\ve}^{1,-} \ge \lambda_{\ve}^{2,-} \ge \ldots \ge \lambda_{\ve}^{j,-} \ge \ldots -\infty ~~\text{as } j \rightarrow \infty.& 
     \end{array}
 \end{align*} 
Here, we will focus on the positive part of the spectrum when $\langle\rho\rangle > 0$, and the negative part will be discussed in the upcoming sections.

The above relation gives a lower bound for $\lambda_{\ve}^{j,+}$ independent of $\ve$. The following theorem gives an upper bound for $\lambda_{\ve}^{j,+}$.

\begin{theorem}\label{main_theorem_section_6}
    Suppose $(H1)-(H2)$ are satisfied. If $\lambda_{\ve}^{j,+}$ stands for the $j^{th}$ positive eigenvalue of problem \eqref{orig-prob} and $u_{\ve}^{j,+}$ for the corresponding eigenfunction, then the following results hold if $\langle\rho\rangle>0$
    \begin{itemize}
        \item[(i)] $\lambda_{\ve}^{j,+} = O(1)$, $~j=1,2,\ldots$,
        \item[(ii)] $\lambda_{\ve}^{j,+} \rightarrow\lambda^{j,+}$, as $\ve\rightarrow 0$,
        \item[(iii)] $T_{\ve}(u_{\ve}^{j,+}) \rightarrow u^{j,+}$ strongly in $L^{2}(\Omega\times\omega_{0})$, as $\ve\rightarrow 0$,\\
        
        $T_{\ve}(\nabla u_{\ve}^{j,+}) \rightharpoonup (I + \nabla_{y}\chi(y))\nabla_{x'}u^{j,+}$, weakly in $L^{2}(\Omega\times\omega_{0})$ as $\ve\rightarrow 0$,
    \end{itemize}
    where $(\lambda^{j,+},u^{j,+})$ is the $j^{th}$ eigenpair of the limit spectral problem 
    \begin{equation}\label{limit_spectrl_prob_positive_spectrum}
\left\{
\begin{aligned}
 &-\mathrm{div}(q_{0} \nabla_{x'} u) = \lambda \langle \rho \rangle u,  &&\text{in } \Omega,\\
 &~~~~~~~~~~~~~u(x') = 0, &&\text{on } \partial \Omega,
\end{aligned}
\right.
\end{equation}   
where $q_0 = \frac{1}{|\omega_{0}|} \int_{\omega_{0}}\nabla_{y'}(y + \chi(y)) \, dy$.
\end{theorem}
\begin{proof}
$(i)$
The $j^\text{th}$ eigenvalue of \eqref{orig-prob} has the formula, (see \cite{PaPi-JDE-2011}):
\begin{align*}
    \lambda_{\ve}^{j,+} = \min_{\substack{{W\subset H^{1}(\Omega_{\ve},\Gamma_{\ve})}\\ \text{dim}(W)=j}} \max_{\substack{{u_{\ve}\in W}\\{\int_{\Omega_{\ve}}\rho_{\ve}u_{\ve}^{2}\,dx >0}}} \frac{\int_{\Omega_{\ve}}|\nabla u_{\ve}|^{2}\,dx}{\int_{\Omega_{\ve}}\rho_{\ve}u_{\ve}^{2}\,dx}.
\end{align*}
Let $(\mu^{k},v_{k})$ be the $k^\text{th}$ eigenpair of the following problem
\begin{align*}
    -\Delta v(x')&= \mu \langle\rho\rangle v(x'), ~~~
    \text{in } \Omega\\
    v(x')&=0, ~~~~~~~~~~ \text{on }\partial\Omega.
\end{align*}
Suppose that $\mu^1,\mu^2,\cdots,\mu^{j}, \dots$ are eigenvalues of the above problem and the eigenspace of $\mu^{j}$ is spanned by $\{v_{k}(x')\}_{k=1}^{j}$, with $v_{k}(x')\in H^{1}_{0}(\Omega)$. As $H^{1}_{0}(\Omega)\subset H^{1}(\Omega_{\ve}, \Gamma_{\ve})$, by considering them as constants in the $x_n$ coordinate, we can choose $W = \text{Span}\{v_{1}(x'), v_{2}(x'), \ldots, v_{j}(x')\}$ in the formula for $\lambda_{\ve}^{j,+}$. Choosing $v(x') = \displaystyle\sum_{k=1}^{j}c_{k}v_{k}(x')$, for some constants $c_k \in \mathbb{R}$, as a test function in the formula for $\lambda_{\ve}^{j,+}$, we get
\begin{align*}
    \lambda_{\ve}^{j,+} &\le \max_{\substack{{u_{\ve}\in W}\\{\int_{\Omega_{\ve}}\rho_{\ve}u_{\ve}^{2}\,dx >0}}} \frac{\int_{\Omega_{\ve}}|\nabla u_{\ve}|^{2}\,dx}{\int_{\Omega_{\ve}}\rho_{\ve}u_{\ve}^{2}\,dx},\\
    &\\
    &= \max_{c_k} \frac{\int_{\Omega_{\ve}}| \sum_{k=1}^{j}c_{k}\nabla v_{k}(x')|^{2}\,dx}{\int_{\Omega_{\ve}}\rho_{\ve}|\sum_{k=1}^{j}c_{k}v_{k}(x')|^{2}\,dx}\\
    &\\
    &\le\max_{c_k}\le \frac{\displaystyle \sum_{k=1}^{j}c_{k}^{2}\int_{\Omega_{\ve}}|\nabla v_{k}(x')|^{2}\, dx}{\displaystyle\int_{\Omega_{\ve}}\rho_{\ve}|\sum_{k=1}^{j}c_{k}v_{k}(x')|^{2}\, dx}\\
    \end{align*}
    Applying property $(4)$ of proposition \ref{prop_unfolding_properties}, we arrive at
    \begin{align*}
    \lambda_{\ve}^{j,+}&\le \max_{c_k}\frac{\displaystyle \sum_{k=1}^{j}c_{k}^{2}\left[\ve \int_{\Omega\times\omega_{0}}|T_{\ve}(\nabla v_{k}(x'))|^{2}\, dx'dy + \ve\, \frac{1}{\ve} \int_{\hat{\Lambda}_{\ve}}|\nabla v_{k}(x')|^{2}\, dx\right]}{\displaystyle\left[\ve \int_{\Omega\times\omega_{0}}\rho(y)|\sum_{k=1}^{j}c_{k}T_{\ve}(v_{k}(x'))|^{2}\, dx'dy + \ve \frac{1}{\ve}\int_{\hat{\Lambda}_{\ve}}\rho_{\ve}|\sum_{k=1}^{j}c_{k}v_{k}(x')|^{2}\, dx\right]}
    \end{align*}

    As $T_{\ve}(v_{k}(x'))$ converges to $v_{k}(x')$, strongly in $L^{2}(\Omega\times\omega_{0})$, so $T_{\ve}(v_{k}(x')) = v_{k}(x') + o(1)$ as $\ve\rightarrow 0$. Then by the linearity, $\displaystyle T_{\ve}(\sum_{k=1}^{j}c_{k} v_{k}(x')) = \sum_{k=1}^{j}c_{k}v_{k}(x') + o(1)$ as $\ve\rightarrow 0$. Also by u.c.i., $\frac{1}{\ve}\int_{\hat{\Lambda}_{\ve}}|T_{\ve}(\nabla v_{k}(x'))|^{2}\,dx = o(1)$, as $\ve\rightarrow 0$. Using this convergences for the functions $v_{k}(x')$, and $\nabla v_{k}(x')$, for all $k=1,\ldots,j$,
    \begin{align*}
    \lambda_{\ve}^{j.+} &\le \max_{c_k}\frac{\displaystyle\sum_{k=1}^{j}c_{k}^{2}\left[\ve\frac{1}{|\omega_{0}|}\int_{\Omega\times\omega_{0}}|\nabla v_{k}(x')|^{2}\,dx'dy + o(\ve)\right]}{\displaystyle\sum_{k=1}^{j}c_{k}^{2}\left[\ve\frac{1}{|\omega_{0}|}\int_{\Omega\times\omega_{0}} \rho(y)| v_{k}(x')|^{2}\,dx'dy + o(\ve)\right]}\\
    &\\
    &= \max_{c_k}\frac{\displaystyle\sum_{k=1}^{j}c_{k}^{2}\left[\ve \int_{\Omega}|\nabla v_{k}(x')|^{2}\,dx' + o(\ve)\right]}{\displaystyle\sum_{k=1}^{j}c_{k}^{2}\left[\ve\langle\rho\rangle\int_{\Omega}| v_{k}(x')|^{2}\,dx' + o(\ve)\right]}\\
    &\\
    &= \max_{c_k}\frac{\displaystyle\sum_{k=1}^{j}c_{k}^{2}\left[\ve\mu^{k}\langle\rho\rangle\int_{\Omega}|v_{k}(x')|^{2}\,dx' + o(\ve)\right]}{\displaystyle\sum_{k=1}^{j}c_{k}^{2}\left[\ve\langle\rho\rangle\int_{\Omega}| v_{k}(x')|^{2}\,dx' + o(\ve)\right]}\\
    &\\
    & \le \mu^{j} \, \max_{c_k}\frac{\displaystyle\sum_{k=1}^{j}c_{k}^{2}\left[\ve\langle\rho\rangle\int_{\Omega}|v_{k}(x')|^{2}\,dx' + o(\ve)\right]}{\displaystyle\sum_{k=1}^{j}c_{k}^{2}\left[\ve\langle\rho\rangle\int_{\Omega}| v_{k}(x')|^{2}\,dx' + o(\ve)\right]} = \mu^{j}.
\end{align*}
Therefore, $\lambda_{\ve}^{j,+} \le \mu^{j}$, for all $j= 1,2, \ldots, \infty$, which shows $\lambda_{\ve}^{j,+} = O(1)$. Thus, upto a subsequence
\begin{align*}
    \lambda_{\ve}^{j,+} \rightarrow \lambda^{j,+}, ~~\text{as } \ve \rightarrow 0.
\end{align*}

\noindent
$(ii)$
 The weak formulation of the spectral problem \eqref{orig-prob} is: find $(u_{\ve},\lambda_{\ve}) \in (H^{1}(\Omega_{\ve}, \Gamma_{\ve})\setminus\{0\}, \mathbb{R})$ such that
 \begin{align}\label{average_positive_weak-formulation}
     \int_{\Omega_{\ve}} \nabla u_{\ve} \cdot \nabla \phi \, dx = \lambda_{\ve} \int_{\Omega_{\ve}} \rho(\frac{x}{\ve}) u_{\ve} \phi \, dx, ~~\forall \phi \in H^{1}(\Omega_{\ve}, \Gamma_{\ve}).
 \end{align}
 Taking $\phi= u_{\ve}$ as a test function and assuming the normalization $|||u_{\ve}|||_{L^{2}(\Omega_{\ve})}=1$, we get the following a priori estimate
 \begin{align*}
     |||u_{\ve}|||_{H^{1}(\Omega_{\ve},\Gamma_{\ve})}\le C.
 \end{align*}
 Applying u.c.i in the above weak formulation \eqref{average_positive_weak-formulation},
 \begin{align*}
     &\int_{\Omega \times \omega_{0}} T_{\ve}(\nabla u_{\ve}) \cdot T_{\ve}(\nabla \phi) \, dx' dy +\frac{1}{\ve}\int_{\hat{\Lambda}_{\ve}}\nabla u_{\ve}\cdot \nabla \phi\, dx\\
     &~= \lambda_{\ve} \int_{\Omega \times\omega_{0}} T_{\ve}(\rho(\frac{x}{\ve})) T_{\ve}(u_{\ve}) T_{\ve}(\phi) \, dx' dy\nonumber + \frac{\lambda_{\ve}}{\ve}\int_{\hat{\Lambda}_{\ve}}\rho(\frac{x}{\ve})u_{\ve}\phi\,dx.
 \end{align*}
Recall that $\rho$ is $1$-periodic in the first $n-1$ variables, i.e. in $y'$. The property $(4)$ of Proposition \ref{prop_unfolding_properties} implies
    $T_{\ve}(\rho(\frac{x}{\ve})) = \rho(y)$.
 Then the above identity can be expressed as
 \begin{align}\label{unfolding_weakform_positive_spectrm}
     &\int_{\Omega \times \omega_{0}} T_{\ve}(\nabla u_{\ve}) \cdot T_{\ve}(\nabla \phi) \, dx' dy +\frac{1}{\ve}\int_{\hat{\Lambda}_{\ve}}\nabla u_{\ve}\cdot \nabla \phi\, dx\nonumber\\
     &~= \lambda_{\ve} \int_{\Omega \times\omega_{0}}\rho(y) T_{\ve}(u_{\ve}) T_{\ve}(\phi) \, dx' dy + \frac{\lambda_{\ve}}{\ve}\int_{\hat{\Lambda}_{\ve}}\rho(\frac{x}{\ve})u_{\ve}\phi\,dx.
 \end{align}
 The Propositions \ref{prop_uci_i}, \ref{prop_uci_ii}, and Theorem \ref{bvp_grad_conv} gives $\ve\rightarrow 0$
\begin{align*}
     \int_{\Omega \times \omega_{0}} (\nabla_{x'} u + \nabla_{y} u_{1}) \cdot \nabla_{x'} \phi \, dx' dy &= \lambda \int_{\Omega \times \omega_{0}} \rho(y) u \phi(x',0) \, dx' dy.
     \end{align*}
In other words, Theorem \ref{Theorem_limit problem} shows    
     \begin{align*}
     \int_{\Omega} \Big[ \int_{\omega_{0}} \nabla_{y'}(y + \chi) \, dy \Big] \nabla_{x'} u \cdot \nabla_{x'} \phi \, dx' &= \lambda \int_{\Omega} \Big( \int_{\omega_{0}} \rho(y) \, dy\Big)  u \phi \, dx'.
     \end{align*}
This can be written as 
     \begin{align*}
     \int_{\Omega} q_{0} \nabla_{x'} u \cdot \nabla_{x'} \phi \, dx' = \lambda \langle  \rho \rangle \int_{\Omega} u \phi \, dx', ~\forall \phi \in H^{1}_{0}(\Omega),
 \end{align*}
  where $q_0=\int_{\omega_{0}} \nabla_{y'}(y + \chi) \, dy$. The above identity is the weak formulation of the following limit spectral problem

 \begin{equation*}
\left\{
\begin{aligned}
 &-\mathrm{div}(q_{0} \nabla_{x'} u) = \lambda \langle \rho \rangle u,  &&\text{in } \Omega,\\
 &~~~~~~~~~~~~~u(x') = 0, &&\text{on } \partial \Omega.
\end{aligned}
\right.
\end{equation*}
The equation \eqref{limit_spectrl_prob_positive_spectrum} possesses an increasing sequence of positive eigenvalues diverging to $+\infty$, i.e.,
\begin{align*}
    0<\lambda^{1,+}< \lambda^{2,+} \le \ldots \le \lambda^{j,+}\le \ldots \rightarrow +\infty, ~\text{as } j \rightarrow\infty,
\end{align*}
and the first eigenvalue of \eqref{limit_spectrl_prob_positive_spectrum} is simple.
\end{proof}
\begin{remark}
    The asymptotics of the negative eigenvalues when $\langle\rho\rangle<0$ can be obtained by following a similar procedure by replacing $\rho$ by $-\rho$ in the above proof.
\end{remark}
\section{The positive part of the spectrum when $\langle\rho\rangle < 0$.}\label{section_7}
In this section, we study the asymptotic behavior of the positive spectrum when $\langle\rho\rangle<0$. Since the corresponding eigenfunctions exhibit rapid oscillations, we employ a factorization technique to identify their asymptotic behavior. The first factor is chosen as the positive principal eigenfunction of an auxiliary spectral cell problem, which captures the rapid oscillations. The second factor then satisfies a new spectral problem that determines the remaining part of the asymptotic behavior.
Consider the auxiliary spectral cell problem
 \begin{align}
 \label{eq: auxiliary_cell_problem}
 \begin{cases}
     &-\Delta_{y} \psi(y) = \mu \rho(y) \psi(y), \quad \text{in } \omega_{0},\\
     &\nabla_{y} \psi \cdot \nu = 0, \quad~~~~~~~ \text{on } S^{\pm}\cup G,\\
    & ~~~~~~~y' \mapsto \psi(y) ~~\text{is }1-\text{periodic.}  
 \end{cases}
 \end{align}
 To study the weak solution of the problem, we introduce the following Sobolev space
 $$H^{1}_{\text{per}}(\omega_{0}) = \{ u\in H^{1}(\omega_{0}): u \text{ is $1$-periodic in the first $n-1$ variables}\}.$$
 The weak formulation of \eqref{eq: auxiliary_cell_problem} reads: find $\psi\in H^{1}_{\text{per}}(\omega_{0}) \setminus \{0\}, ~\mu\in \mathbb{R}$ such that
 \begin{align*}
     \int_{\omega_{0}}\nabla_{y}\psi\cdot\nabla_{y}\phi\, dy = \mu\int_{\omega_{0}}\rho(y)\psi\,\phi\, dy,~~ \text{for all } \phi\in H^{1}_{\text{per}}(\omega_{0}).
 \end{align*}
 
The existence of a positive principal eigenvalue with a non-constant eigenfunction follows from the following lemma; its proof can be found in Lemma 3.9 of \cite{BROWN_Lin_JMAA-1980}.
Let us introduce the following set, which will be used in the next lemma
$$\mathcal{D}(-\Delta_{y}) = \{ v\in H^{2}(\omega_{0}): \nabla_{y}\psi \cdot n|_{S^{\pm}\cup G} = 0, \, y' \mapsto \psi(y)\, \text{is $1$-periodic }\}.$$
 \begin{lemma}
     Let the hypotheses $(H1)-(H2)$ hold. If $\langle\rho\rangle= \int_{\omega_{0}}\rho\, dy<0$, there exist $\delta>0, \gamma>0$ such that for all $\psi \in \mathcal{D}(-\Delta_{y})$ satisfying 
     \begin{align*}
         \int_{\omega_{0}}\rho\psi^{2}\, dy > -\gamma \int_{\omega_{0}}\psi^{2}\, dy.
     \end{align*}
 Then, we have 
     \begin{align*}
         \int_{\omega_{0}}\psi^{2}\, dy \le \frac{1}{\delta} \int_{\omega_{0}} |\nabla_{y}\psi|^{2}\, dy.
     \end{align*}
 \end{lemma}

 It is clear that for a non-zero constant $\psi$,  the Friedrich inequality is not satisfied. The negative average of $\rho$ does not allow $\psi$ to be a constant. The existence of a non-trivial principal eigenvalue is ensured by the following Lemma.
 \begin{lemma}\label{lemma_Psi_positive_upto_boundary}
     Let hypotheses $(H1)-(H2)$ hold.
If $\int_{\omega_{0}} \rho\, dy <0$, there exists a unique positive principle eigenvalue $\mu_{1}$ of \eqref{eq: auxiliary_cell_problem} for which the corresponding eigenfunction does not vanish in $\omega_{0}$, and
         \begin{align*}
             \mu_{1} = \inf_{\substack{{\psi\in\mathcal{D}(-\Delta_{y})}\\{\int_{\omega_{0}}\rho \psi^{2}\,dy >0}}} \frac{\int_{\omega_{0}}|\nabla_{y}\psi|^{2}\, dy}{\int_{\omega_{0}}\rho \psi^{2}\, dy}.
         \end{align*}
         
         The eigenfunction $\Psi$ corresponding to $\mu_{1}$ can be chosen as positive and normalized by $\int_{\omega_{0}}\rho\Psi^{2}\, dy =1$. Furthermore, the principal eigenfunction $\Psi$ can be chosen to be positive on $\overline{\omega_{0}}$.  
 \end{lemma}
\begin{proof}
    The existence of a unique positive principal eigenvalue of \eqref{eq: auxiliary_cell_problem} for $\langle\rho\rangle<0$, with a corresponding eigenfunction that can be chosen positive, is established in \cite{BROWN_Lin_JMAA-1980}. We now prove that $\Psi$ can be chosen to be positive in $\overline{\omega_{0}}$.

As $\Psi>0$ is an eigenfunction corresponding to $\mu_1$ of \eqref{eq: auxiliary_cell_problem}, $\Psi$ is also an eigenfunction corresponding to the eigenvalue $r=k$ of the operator $T_k$ given by
    \begin{align} \label{eq:shifted_cell_problem}
        T_{k}\psi = T_{0}\psi + k \psi:= &-\Delta_{y}\psi - \mu_{1}\rho\psi + k\psi = r \psi ~~\text{in } \omega_{0},\nonumber\\
        &~~~~~~~~~~\nabla_{y}\psi\cdot \nu = 0 ~~\text{ on } S^{\pm}\cup G,\\
       &~~~~~~~~~~~y'\mapsto \psi(y) \text{ is $1$-periodic.}\nonumber
    \end{align}
The spectrum of \eqref{eq:shifted_cell_problem} is discrete for sufficiently large $k$ and consists of a countable number of eigenvalues. The first eigenvalue $r_1$ is simple and the corresponding eigenfunction $\psi_{1}$ can be chosen positive. Clearly, $(r_i, \psi_i)$ is an eigenpair of $T_k$ if and only if $(r_i -k, \psi_i)$ is an eigenpair of $T_0$. Because the eigenfunction $\Psi$ is positive,\\
\begin{align*}
    \int_{\omega_{0}}\Psi(y)\psi_{1}(y)\, dy >0.
\end{align*}
As $\Psi$ is an eigenfunction corresponding to some eigenvalue in the spectrum $T_k$, $\Psi$ must be an eigenfunction corresponding to $r_1$ due to the fact that the eigenfunctions corresponding to distinct eigenvalues are orthogonal. Then $\Psi \in \text{span}\{\psi_{1}\}$, as $r_1$ is simple. Now rewriting the equation \eqref{eq:shifted_cell_problem} with respect to $\psi_1$
\begin{align} \label{eq:shifted_cell_problem1}
        T_{k}\psi_1 = T_{0}\psi_1 + k \psi_1:= &-\Delta_{y}\psi_1 +(k - \mu_{1}\rho)\psi_1 = r_1 \psi_1 ~~\text{in } \omega_{0},\\
        &~~~~~~~~~~\nabla_{y}\psi_1\cdot \nu = 0 ~~\text{ on } S^{\pm}\cup G,\nonumber\\
       &~~~~~~~~~~~y'\mapsto \psi_1(y) \text{ is $1$-periodic.}\nonumber
    \end{align}

For sufficiently large $k$, since $\psi_1>0$ in $\omega_{0}$, it follows from \eqref{eq:shifted_cell_problem1} that $T_k\psi_1 \ge0$, and $k-\mu_1\rho\ge 0$ in $\omega_0$. The domain $\omega_{0}$ satisfies the interior ball condition at each point of the boundary $S^{\pm}\cup G$. Suppose at some point $y_0\in S^{\pm}\cup G$, $\psi_1$ satisfies $\psi_1(y_0)=0$. Then by Hopf's lemma
\begin{align*}
    \frac{\partial \psi_1}{\partial \nu}(y_0) = \nabla_{y}\psi_1
\cdot \nu|_{y=y_0} =0,
\end{align*}
which is a contradiction to the boundary condition of $\psi_1$. Therefore, $\psi_1$ cannot vanish at any point on the boundary, and so is $\Psi$. Therefore, $\Psi$ can be chosen positive upto the boundary $\partial \omega_{0}$.
\end{proof}
\begin{remark}
    Suppose $h_{\pm}\in C^{0,1}((0,1)^{n-1})$, and $T_{0}$ is of class $C^{0,1}$, then $\omega_{0}$ is of class $C^{0,1}$. By elliptic regularity, the eigenfunctions of \eqref{eq: auxiliary_cell_problem} are in $C^{0,1}(\overline{\omega_{0}'})$ in any compactly contained subset $\omega_{0}'$ of $\omega_{0}$. Then, using reflection inside the neighbourhood of an arbitrary point on the boundary, it can be shown, following the same steps as in \cite{PaPi-DCDS-2009}, that $\psi$ satisfies a similar equation to \eqref{eq: auxiliary_cell_problem}. By elliptic regularity for the equations satisfied by $\psi$ on both sides of the boundary, $\psi\in H^{1}_{\text{per}}(\omega_{0})\cap C^{0,1}(\overline{\omega_{0}})$.
\end{remark}
\subsection{Factorization}
The positive eigenvalue of \eqref{orig-prob} is of order $\frac{1}{\varepsilon^{2}}$, when $\langle \rho\rangle<0$; see \cite{NaPaPi-ARMA2011}. We introduce the transformation
$ u_{\varepsilon}(x) = \Psi\left(\frac{x}{\varepsilon}\right)v_{\varepsilon}(x)
$, and shift the spectrum according to
$ \lambda_{\varepsilon} = \frac{\mu}{\varepsilon^{2}}+\nu_{\varepsilon}, $
where $\mu$ is the positive principal eigenvalue of the cell problem \eqref{eq: auxiliary_cell_problem}, and $\Psi$ is the corresponding eigenfunction. Then, multiplying the resulting equation by $\Psi$ we obtain the spectral problem for the eigenpair $(\nu_{\ve}, v_{\ve})$
 \begin{align}
 \label{eq:factorization_spctrl_problem}
     \begin{cases}
         &-\mathrm{div}(\Psi_{\ve}^{2} \nabla v_{\ve}) = \nu_{\ve} \rho_{\Psi}^{\ve} v_{\ve}, \quad ~\text{in } \Omega_{\ve},\\
         &~~~~~ \Psi_{\ve}^{2} \nabla v_{\ve} \cdot \nu = 0, \quad \text{on } G_{\ve}\cup S_{\ve}^{\pm},\\
         &~~~~~~~~~~~ v_{\ve}(x) = 0, \quad~~~~~~~~ \text{on } \Gamma_{\ve},
     \end{cases}
 \end{align}
where $$\nu_{\ve}=\frac{\mu}{\ve^{2}} - \lambda_{\ve}, ~~\rho_{\Psi}^{\ve}= \rho(y)\Psi(y)^{2}|_{y=\frac{x}{\ve}}.$$
The weak formulation of \eqref{eq:factorization_spctrl_problem} is: find $(v_{\ve},\nu_{\ve}) \in H^{1}(\Omega_{\ve}, \Gamma_{\ve}) \setminus \{0\} \times \mathbb{R}$ such that
\begin{align}
\label{eq:weak_formulation_avg_negative}
    \int_{\Omega_{\ve}} \Psi_{\ve}^{2} \, \nabla v_{\ve} \cdot \nabla \phi \, dx = \nu_{\ve}\int_{\Omega_{\ve}}\rho_{\Psi}^{\ve}\, v_{\ve} \, \phi\, dx, ~~\forall ~ \phi \in H^{1}(\Omega_{\ve},\Gamma_{\ve}).
\end{align}
\subsection{Estimate for eigenvalues:}
We next establish a uniform estimate for the eigenvalues $\nu_{\varepsilon}$ in the following lemma.
\begin{lemma}\label{lemma_estimate_eigenvalue_-ve_avg}
    Suppose $(H1)-(H2)$ are satisfied. Then the eigenvalues of the problem \eqref{eq:factorization_spctrl_problem} satisfies the relation
    \begin{align*}
        C \le \nu_{\ve}^{j} \le C', ~~\forall ~j
    \end{align*}
    for some positive constants $C,C'$ independent of $\ve$.
\end{lemma}
\begin{proof}
We begin by estimating the first eigenvalue.
The first eigenvalue is given by
\begin{align*}
    \nu_{\ve}^1 = \inf_{\substack{{v_{\ve} \in H^{1}(\Omega_{\ve},\Gamma_{\ve})}\\{\int_{\Omega_\ve}\rho_\Psi^\ve v_\ve^2\, dx>0}}} \frac{\int_{\Omega_{\ve}}\Psi_{\ve}^{2}\nabla v_{\ve}\cdot \nabla v_{\ve} \, dx}{\int_{\Omega_{\ve}}\rho_{\Psi}^{\ve}v_{\ve}^{2}\, dx}.
\end{align*}
By H\"older's inequality
\begin{align*}
    \nu_{\ve}^1 &\ge \inf_{\substack{{v_{\ve} \in H^{1}(\Omega_{\ve},\Gamma_{\ve})}\\{\int_{\Omega_\ve}v_\ve^2\, dx>0}}} \frac{\displaystyle\int_{\Omega_{\ve}}\Psi_{\ve}^{2}\nabla v_{\ve}\cdot \nabla v_{\ve} \, dx}{\displaystyle\|\rho_{\Psi}\|_{L^{\infty}(\omega_{0})}\int_{\Omega_{\ve}}v_{\ve}^{2}\, dx}\\
    &\\
    &\ge \inf_{\substack{{v_{\ve} \in H^{1}(\Omega_{\ve},\Gamma_{\ve})}\\{\int_{\Omega_\ve} v_\ve^2\, dx>0}}} \frac{\displaystyle\min_{\overline{\omega_{0}}}|\Psi|^{2}\int_{\Omega_{\ve}}|\nabla v_{\ve}|^{2} \, dx}{\displaystyle\|\rho_{\Psi}\|_{L^{\infty}(\omega_{0})}\int_{\Omega_{\ve}}v_{\ve}^{2}\, dx}\\
    &\\
    &\ge  \frac{\displaystyle\min_{\overline{\omega_{0}}}|\Psi|^{2}}{\displaystyle\|\rho_{\Psi}\|_{L^{\infty}(\omega_{0})}C},
\end{align*}
where $C$ is the Poincar\'e constant. Therefore $\nu_{\ve}^1\ge C$, for some constant $C$ independent of $\ve$.
We choose a test function $v \in H^1_0(\Omega)$, satisfying the following equation
\begin{align*}
    -\Delta v(x') &= \lambda\langle\rho_{\Psi}\rangle
v(x') ~~~\text{in }\Omega,\\
v(x') &= 0 ~~~\text{on }\partial\Omega.
\end{align*}
Therefore
\begin{align*}
     \nu_{\ve}^{1} &\le \frac{\displaystyle\|\Psi\|^{2}_{L^{\infty}(\omega_{0})}\int_{\Omega_{\ve}} \left|\nabla v(x')\right|^{2} \, dx}{\displaystyle\int_{\Omega_{\ve}}\rho_{\Psi}^{\ve}v(x')^{2}\,dx}\\
     &= \frac{\displaystyle\|\Psi\|^{2}_{L^{\infty}(\omega_{0})} ~ \ve(h_+ + h_-) \int_{\Omega} \left|\nabla v(x')\right|^{2} \, dx' }{\displaystyle\int_{\Omega_{\ve}}\rho_{\Psi}^{\ve}v(x')^{2}\,dx}\\
     &= \frac{\displaystyle\|\Psi\|^{2}_{L^{\infty}(\omega_{0})}\lambda\langle\rho_{\Psi}\rangle \ve(h_+ + h_-) \int_{\Omega} v(x')^2 \, dx' ~ }{\displaystyle\int_{\Omega_{\ve}}\rho_{\Psi}^{\ve}v(x')^{2}\,dx}.
\end{align*}
Now $\int_{\Omega_{\ve}}\rho_{\Psi}^{\ve}v(x')^{2} = \ve \langle\rho_{\Psi}\rangle\int_{\Omega}v(x')^2\, dx' + o(\ve)$, for very small $\ve$, by unfolding criterion of integrals. Therefore
\begin{align*}
    \nu_\ve^1 &\le \|\Psi\|^2_{L^\infty(\omega_0)}\lambda\langle\rho_{\Psi}\rangle (h_+ +h_-) \frac{\displaystyle\int_{\Omega}v(x')^2\, dx'}{\displaystyle\langle\rho_{\Psi}\rangle\int_{\Omega}v(x')^2\, dx' + o(1)}\\
    &= \|\Psi\|^2_{L^\infty(\omega_0)}\lambda (h_+ +h_-) \frac{\displaystyle\int_{\Omega}v(x')^2\, dx'}{\displaystyle\int_{\Omega}v(x')^2\, dx' + o(1)}\\
    &\le \|\Psi\|^2_{L^\infty(\omega_0)}\lambda (h_+ +h_-)=C',
\end{align*}
where $C'$ is a constant independent of $\ve$.
Therefore,
\begin{align*} \frac{\displaystyle\min_{\overline{\omega_{0}}}|\Psi|^{2}}{\displaystyle\|\rho_{\Psi}\|_{L^{\infty}(\omega_{0})}C} \le 
   \nu_{\ve}^{1}
   \le
   \|\Psi\|^2_{L^\infty(\omega_0)}\lambda (h_+ +h_-),
\end{align*}
which implies
\begin{align*}
    C \le \nu_{\ve}^{1} \le C',
\end{align*}
and $\nu_{\ve}^{1} = O(1)$, for very small $\ve$. Similar estimates can be established for the other eigenvalues using min-max principles.
\end{proof}

\noindent
\begin{theorem}
   The solution $v_{\ve}$  of \eqref{eq:factorization_spctrl_problem} with the normalization $|||v_{\ve}|||_{L^{2}(\Omega_{\ve})}=1$ satisfies the following a priori estimate
    \begin{align*}
     |||\nabla v_{\ve}|||_{L^{2}(\Omega_{\ve})}\le C,
    \end{align*}
    where $C$ is a constant independent of $\ve$.
\end{theorem}
\begin{proof}
    The weak formulation of \eqref{eq:factorization_spctrl_problem} reads as: find $v_{\ve}\in H^{1}(\Omega_{\ve},\Gamma_{\ve})$ such that
\begin{align*}
    \int_{\Omega_{\ve}}\Psi_{\ve}^{2}\nabla v_{\ve}\cdot \nabla \phi\, dx = \nu_{\ve}\int_{\Omega_{\ve}}\rho_{\Psi}^{\ve}v_{\ve}\phi\, dx, ~\forall \phi\in H^{1}_{0}(\Omega_{\ve},\Gamma_{\ve}).
\end{align*}
As $\Psi$ is positive upto the boundary of $\omega_{0}$ by lemma \ref{lemma_Psi_positive_upto_boundary}, therefore we have the following estimate
\begin{align*}
    \min_{\overline{\omega_0}}|\Psi_{\ve}|\|\nabla v_{\ve}\|_{L^{2}(\Omega_{\ve})}\le C \|v_{\ve}\|_{L^{2}(\Omega_{\ve})}.
\end{align*}
We get by multiplying both sides of the above inequality with $\ve^{-1/2}$
\begin{align*}
    \min_{\overline{\omega_0}}|\Psi_{\ve}|~|||\nabla v_{\ve}|||_{L^{2}(\Omega_{\ve})}\le C |||v_{\ve}|||_{L^{2}(\Omega_{\ve})}.
\end{align*}
Using the normalization $|||v_{\ve}|||_{L^{2}(\Omega_{\ve})}=1$, the estimate is given by

\begin{align*}
     \label{apriori_-ve}
     |||\nabla v_{\ve}|||_{L^{2}(\Omega_{\ve})}\le C,
\end{align*}
where $C$ is independent of $\ve$.
\end{proof}
\begin{theorem}\label{main_theorem_section_7}
    Suppose $(H1)-(H2)$ are satisfied. If $\nu_{\ve}^{j,+}$ stands for the $j^{th}$ positive eigenvalue of problem \eqref{eq:factorization_spctrl_problem} and $v_{\ve}^{j,+}$ for the corresponding eigenfunction, then the following results hold if $\langle\rho\rangle<0$
    \begin{itemize}
        \item[(i)] $\nu_{\ve}^{j,+} = O(1)$, $\forall ~j=1,2,\ldots$,
        \item[(ii)] $\nu_{\ve}^{j,+} \rightarrow\nu^{j,+}$, as $\ve\rightarrow 0$,
        \item[(iii)] $T_{\ve}(v_{\ve}^{j,+}) \rightarrow v^{j,+}$ strongly in $L^{2}(\Omega\times\omega_{0})$, as $\ve\rightarrow 0$,\\
        
        $T_{\ve}(\nabla v_{\ve}^{j,+}) \rightharpoonup (I + \nabla_{y}\chi(y))\nabla_{x'}v^{j,+}$, weakly in $L^{2}(\Omega\times\omega_{0})$ as $\ve\rightarrow 0$,
    \end{itemize}
    where $(\nu^{j,+},u^{j,+})$ is the $j^{th}$ eigenpair of the limit spectral problem 
    \begin{equation}\label{limit_spectrl_prob_negative_spectrum}
\left\{
\begin{aligned}
 &-\mathrm{div}(q_{0} \nabla_{x'} v) = \nu \langle \rho_\Psi \rangle v,  &&\text{in } \Omega,\\
 &~~~~~~~~~~~~v(x') = 0, &&\text{on } \partial \Omega,
\end{aligned}
\right.
\end{equation} 
and $q_{0} =\displaystyle\frac{1}{|\omega_{0}|} \int_{\omega_{0}}\Psi(y)^2\,\nabla_{y'}(y + \chi(y)) \, dy$, and $\chi(y)$ satisfies \eqref{eq:cell_problem_-ve_avg}.
\end{theorem}

\begin{proof}
$(i)$ The proof of $\nu_\ve^{j,+} = O(1)$ follows from the proof of Lemma \eqref{lemma_estimate_eigenvalue_-ve_avg}.\\

$(ii)$ From $(i)$, $|\nu_\ve^{j,+}|\le C$, where $C$ is independent of $\ve$. Then there exists $\nu^{j,+}$ such that for a subsequence
\begin{align*}
    \nu_\ve^{j,+} \rightarrow \nu^{j,+},~ \text{as } \ve\rightarrow 0.
\end{align*}

$(iii)$ \textit{Step 1:} {Oscillating test function.}\\
For $\phi \in C_{c}^{\infty}(\Omega),~\psi \in H^{1}_{\text{per}}(\omega_{0})$, define the oscillating test function $w_{\ve}(x)$ as
$$w_{\ve}(x) = \ve \phi(x')\psi\left(\frac{x}{\ve}\right).$$

Taking $w_{\ve}$ as a test function in \eqref{eq:weak_formulation_avg_negative} and applying property $(5)$ of Proposition \ref{prop_unfolding_properties} to both sides, we get
\begin{align*}
    &\int_{\Omega \times \omega_{0}}\Psi^2\,T_{\ve}(\nabla v_{\ve}) \cdot T_{\ve}(\nabla w_{\ve}) \, dx' dy + \frac{1}{\ve}\int_{\hat{\Lambda}_{\ve}}\Psi_\ve^2\nabla v_{\ve}\cdot\nabla w_{\ve}\, dx \\
    &~~~~~~~~~~~= \nu_\ve \int_{\Omega \times \omega_{0}} \rho_\Psi T_{\ve}(v_{\ve})\, T_{\ve}(w_{\ve})\, dx' dy + \frac{1}{\ve}\int_{\hat{\Lambda}_{\ve}}\rho_\Psi^\ve v_{\ve}w_{\ve}\,dx.
\end{align*}
Passing to the limit $\ve \rightarrow 0$ in the above identity, and using the u.c.i., we obtain

\begin{align*}
    \int_{\Omega\times\omega_{0}}\Psi^2\,(\nabla_{x'} v + \nabla_{y} v_{1}) \cdot \phi\nabla_{y}\psi \, dx'dy = 0,\,\forall ~\phi \in C_{c}^{\infty}(\Omega),~\psi \in H^{1}_{\text{per}}(\omega_{0}).
\end{align*}
As $C_{c}^{\infty}(\Omega) \times H^{1}_{\text{per}}(\omega_{0})$ is dense in $L^{2}(\Omega;H^{1}_{\text{per}}(\omega_{0}))$, we get from the above identity
\begin{align}\label{limit_problem_oscillating_test_function_avg_zero}
    \int_{\Omega\times\omega_{0}}\Psi^2\,(\nabla_{x'}v + \nabla_{y}v_{1})\cdot \nabla_{y}\phi \, dx'dy = 0,\, \forall\,  \phi \in L^{2}(\Omega;H^{1}_{\text{per}}(\omega_{0})).
\end{align}
Now, adding the equation \eqref{limit_problem_oscillating_test_function_avg_zero}  and the limit of the weak formulation after taking the test function $\varphi\in H^1_0(\Omega)$, we arrive at
\begin{align*}
    \int_{\Omega \times \omega_{0}}\Psi^2\,(\nabla_{x'}v + \nabla_{y}v_{1})\cdot (\nabla_{x'}\varphi + \nabla_{y}\phi) \, dx' dy = \int_{\Omega \times \omega_{0}}\rho_{\Psi}v\, \varphi \, dx' dy,
\end{align*}
for all $\varphi \in H_{0}^{1}(\Omega)$ and $\phi \in L^{2}(\Omega; H^{1}_{\text{per}}(\omega_{0}))$. By choosing $v_{1}(x',y)= \nabla_{x'}v\cdot\chi(y)$, where $\chi(y)= (\chi_{1}(y),\ldots,\chi_{n}(y))$ the above identity can be rewritten as
\begin{align}\label{eq:weakformulation_limit_porblm_-ve_avg}
\int_{\Omega}\left(\int_{\omega_{0}}\Psi^2\,(I_{n} + \nabla_{y'}\chi(y))\, dy\right)\nabla_{x'}v \cdot \nabla_{x'}\varphi \, dx' = \int_{\Omega}\left(\int_{\omega_{0}}\rho_{\Psi}\, dy \right)v \varphi \, dx', \text{for all } \varphi \in H^{1}_{0}(\Omega),
\end{align}
and $\chi(y)$ satisfies the following problem
\begin{align*}
    \int_{\Omega}\left(\int_{\omega_{0}}\Psi^2\,\nabla_{y'}\chi(y) \cdot\,
     \nabla_{y'}\phi \, dy\right) \nabla_{x'}v \, dx'= -\int_{\Omega}\left( \int_{\omega_{0}}\Psi^{2}\,\nabla_{y_{n}} \chi(y) \cdot \nabla_{y_{n}}\phi \, dy\right) \nabla_{x'}v \, dx'.
\end{align*}
As $v$ is a unique solution of the limit problem \eqref{eq:weakformulation_limit_porblm_-ve_avg} and $v \neq 0$, the cell problem for $\chi(y)$ is given by
\begin{align}\label{eq:cell_problem_-ve_avg}
&\begin{cases}
    &-\mathrm{div}_y(\Psi^2\nabla_{y}\chi_{i})= \frac{\partial\Psi^{2}}{\partial y_{i}}, \quad \text{in } \omega_{0},\\
    &\Psi^{2}\nabla_{y}\chi_{i}\cdot \nu = \Psi^{2}\nu_{i}, \quad ~\text{on } G\cup S^{\pm},\\
    &y'\mapsto \chi_{i}(y) \text{ is } 1-\text{periodic}, ~i=1,\ldots,n-1,
   \end{cases}\\ 
&\text{and,}\nonumber\\
&\begin{cases}
    &-\mathrm{div}_y(\Psi^2\nabla_y\chi_{n})= 0, \quad \text{in } \omega_{0},\\
    &\Psi^{2}\nabla_{y}\chi_{n}\cdot \nu = 0, \quad ~\text{on } G\cup S^{\pm},\\
    &y'\mapsto \chi_{n}(y) \text{ is } 1-\text{periodic},
   \end{cases}\nonumber
\end{align}
where $\chi(y)$ is $1$-periodic in the first $n-1$ variables.
The weak formulation \eqref{weak formulation_limit problem_bvp} of the limit problem for equation \eqref{bvp_spectral_problem} can be written as
\begin{align}
\label{weak formulation_limit problem_bvp_Psi}
    \int_{\Omega}q_{0}\nabla_{x'}u\cdot \nabla_{x'}\varphi \, dx' = \int_{\Omega}\left( \frac{1}{|\omega_{0}|}\int
    _{\omega_{0}} \rho_{\Psi}(y)\, dy\right) \varphi \, dx',
\end{align}
where $q_{0} =\displaystyle\frac{1}{|\omega_{0}|} \int_{\omega_{0}}\Psi(y)^2\,\nabla_{y'}(y + \chi(y)) \, dy$.
\end{proof}
\section{The positive / negative part of the spectrum when $\langle \rho \rangle = 0.$}\label{section_8}
We will study the asymptotics of the spectrum when $\langle \rho \rangle = 0$ in this section. The following lemma gives an estimate of the first positive and negative eigenvalues $\lambda_{\ve}^{1,\pm}$. We follow the techniques given in \cite{NaPaPi-ARMA2011}.
\begin{lemma}
    Suppose the conditions $(H1)-(H2)$ hold. Then for $\langle\rho\rangle =0$, the following hold
    \begin{align*}
    \lambda_{\ve}^{j,\pm} = O(\frac{1}{\ve}),~~j=1,2,3,\cdots.
    \end{align*}
\end{lemma}
 \begin{proof}

 As $\langle \rho \rangle = 0$, there exists a periodic function $J \in (L^{\infty}_{\text{per}}(\omega_{0}))^{n} \cap (H^{1}(\omega_{0}))^{n}$ such that 
 $$\rho(y) = \mathrm{div} J(y) ~~\text{and } J\cdot n = 0\text{ on } G \cup S^{\pm}.$$
 Now, the weak formulation gives
 \begin{align*}
     \int_{\Omega_{\ve}} |\nabla u_{\ve}^{1,+}|^{2} \, dx = \lambda_{\ve}^{1,+} \int_{\Omega_{\ve}} \rho_{\ve} (u_{\ve}^{1,+})^{2} \, dx.
     \end{align*}
     Therefore
     \begin{align*}
         \int_{\Omega_{\ve}} |\nabla u_{\ve}^{1,+}|^{2} \, dx &= \lambda_{\ve}^{1,+} \int_{\Omega_{\ve}} \rho_{\ve} (u_{\ve}^{1,+})^{2} \, dx\\
         &=  \lambda_{\ve}^{1,+} \int_{\Omega_{\ve}} (\mathrm{div}J)(\frac{x}{\ve}) (u_{\ve}^{1,+})^{2} \, dx\\
         &= \lambda_{\ve}^{1,+} \int_{\Omega_{\ve}} \ve \mathrm{div}(J(\frac{x}{\ve})) (u_{\ve}^{1,+})^{2} \, dx\\
         &= -2\lambda_{\ve}^{1,+}  \int_{\Omega_{\ve}} \ve J(\frac{x}{\ve}) \cdot (u_{\ve}^{1,+} \nabla u_{\ve}^{1,+}) \, dx.
     \end{align*}
The Poincar\'e inequality gives 
\begin{align*}
    \|\nabla u_{\ve}^{1,+}\|_{L^{2}(\Omega_{\ve})}^{2} &\le 2 |\lambda_{\ve}^{1,+}|~ \ve \int_{\Omega_{\ve}} |J(\frac{x}{\ve})~u_{\ve}^{1,+}~ \nabla u_{\ve}^{1,+}| \, dx\\
    &\le 2\ve |\lambda_{\ve}^{1,+}| ~\|J(\frac{x}{\ve})\|_{L^{\infty}(\Omega_{\ve})} ~\|u_{\ve}^{1,+}\|_{L^{2}(\Omega_{\ve})} ~\| \nabla u_{\ve}^{1,+})\|_{L^{2}(\Omega_{\ve})}\\
    &\le 2 C \ve\|J\|_{L^{\infty}(\omega_{0})}|\lambda_{\ve}^{1,+}| \|\nabla u_{\ve}^{1,+} \|_{L^{2}(\Omega_{\ve})}^{2}.
\end{align*}
Thus $2 \ve C |\lambda_{\ve}^{1,+}| \ge 1$. That is, $|\lambda_{\ve}^{1,+}| \ge \frac{C}{\ve}$. 

To show the lower bound, choose an oscillating test function $u_\ve = \varphi(x')(1+\ve \tau(x/\ve))$, where $\varphi \in C^\infty_c(\Omega)$ and $\tau \in C^\infty(\mathbb{R}^n)$ is 1-periodic in the first $n-1$ variables with $\int_{\omega_0} \rho \tau ~dy >0$. 
We have 
\begin{align*}
\partial_{x_i}u_\ve&=\partial_{x_i}\varphi(x')\,(1+\ve\tau(x/\ve)))+\varphi(x')\,(\partial_{y_i}\tau)(x/\ve)~~\text{for}~
i<n,~\text{ and} \\
\partial_{x_n}u_\ve &=\varphi(x')\,(\partial_{y_n}\tau)(x/\ve).
\end{align*}
Thus $|\nabla u_\ve(x)|\leq C$ for some $C>0$. This gives
$$
\int_{\Omega_\ve}|\nabla u_\ve|^2dx\le C^2|\Omega_\ve|\le C_1\ve.$$
Again, we can show
$$
\int_{\Omega_\ve}\rho_\ve(u_\ve)^2dx=2  \left(\int_{\omega_0}\rho\tau ~dy\right)~ \|\varphi\|_{L^2(\Omega)}^2\,\ve^2+o(\ve^2)\ \ge\ C \ve^2>0
$$
for $\ve$ small. This implies
$$
\lambda_\ve^{1,+}\le\frac{C_1\,\ve}{C ~\ve^2}=\frac{c_2}{\ve}.
$$
This gives $|\lambda_{\ve}^{1,+}| \le \frac{C}{\ve}$. Similarly, we can show the bound for $\lambda_{\ve}^{1,-}$ and for the other eigenvalues. 
\end{proof}

Substituting $\lambda_{\ve} = \frac{1}{\ve} \nu_{\ve}$, such that $\nu_{\ve}\rightarrow \nu$ as $\ve\rightarrow 0$, and choosing $\rho(\frac{x}{\ve}) = \mathrm{div}J(\frac{x}{\ve}) = \ve \mathrm{div}(J(\frac{x}{\ve}))$ the equation becomes
\begin{align}
\label{spectrl_prob_new_zero_average}
    \begin{cases}
      &-\Delta u_{\ve} = \nu_\ve \mathrm{div}(J(\frac{x}{\ve})) u_{\ve} \quad \text{in } \Omega_{\ve}\\
      &\nabla u_{\ve} \cdot \nu = 0 \quad \text{on } G_{\ve} \cup S_{\ve}^{\pm}\\
      &u_{\ve} = 0 \quad \text{on } \Gamma_{\ve}.
    \end{cases}
\end{align}
The weak formulation of the above problem is
\begin{align}\label{weak_frmulation_avg_zero}
    \int_{\Omega_{\ve}} \nabla u_{\ve} \cdot \nabla \phi \, dx = \nu_\ve \int_{\Omega_{\ve}} \mathrm{div}(J(\frac{x}{\ve})) u_{\ve} \phi \, dx, ~~\text{for all } \phi \in H^{1}(\Omega_{\ve}, \Gamma_{\ve}).
\end{align}
Applying integration by parts on the RHS, we get
\begin{align*}
    \int_{\Omega_{\ve}} \nabla u_{\ve} \cdot \nabla \phi \, dx = -\nu_\ve \int_{\Omega_{\ve}} J(\frac{x}{\ve}) \cdot (\phi\nabla u_{\ve} + u_{\ve}\nabla \phi) \, dx, ~~\text{for all } \phi \in H^{1}(\Omega_{\ve},\Gamma_{\ve}).
\end{align*}
\begin{theorem}\label{main_theorem_section_8}
    Suppose $(H1)-(H2)$ are satisfied. The solution $u_{\ve}$ with the normalization $|||u_{\ve}|||_{L^{2}(\Omega_{\ve})}=1$ of \eqref{spectrl_prob_new_zero_average} satisfies the following a priori estimate
    \begin{align*}
        |||\nabla u_{\ve}|||_{L^{2}(\Omega_{\ve})}\le C,
    \end{align*}
    where $C$ is a constant independent of $\ve$. If $\lambda_{\ve}^{j,\pm}$ stands for the $j^{th}$ positive and negative eigenvalues of problem \eqref{orig-prob} and $u_{\ve}^{j,\pm}$ for the corresponding eigenfunctions, then the following results hold if $\langle\rho\rangle=0$
    \begin{itemize}
        \item[(i)] $\lambda_{\ve}^{j,\pm} = O(\frac{1}{\ve})$, $\forall ~j=1,2,\ldots$,
        \item[(ii)] $\ve\lambda_{\ve}^{j,\pm} \rightarrow \pm\nu^{j}$, as $\ve\rightarrow 0$,
        \item[(iii)] $T_{\ve}(u_{\ve}^{j,\pm}) \rightarrow u^{j,\pm}$ strongly in $L^{2}(\Omega\times\omega_{0})$, as $\ve\rightarrow 0$,\\
        
        $T_{\ve}(\nabla u_{\ve}^{j,\pm}) \rightharpoonup (I + \nabla_{y}\chi(y))\nabla_{x'}u^{j,\pm} + \nu \nabla_y \chi^0 u^{j,\pm}$, weakly in $L^{2}(\Omega\times\omega_{0})$ as $\ve\rightarrow 0$,
    \end{itemize}
    where $(\pm\nu^{j},u^{j,\pm})$ is the $j^{th}$ eigenpair of the limit spectral problem 
    \begin{equation}\label{limit_spectrl_prob_avg_zero}
\left\{
\begin{aligned}
 &-\mathrm{div}(q_{0} \nabla_{x'} u) = \nu^{2}\kappa^{2} u,  &&\text{in } \Omega,\\
 &~~~~~~~~~~~~~u(x') = 0, &&\text{on } \partial \Omega,
\end{aligned}
\right.
\end{equation}
$\chi,~\chi^{0}$ satisfies equations \eqref{eq:cell_problem_avg_zero_chi}, \eqref{eq:cell_problem_avg_zero_chi^0}, and 

$$q_{0} = \frac{1}{|\omega_{0}|}\int_{\omega_{0}}(I + \nabla_{y}\chi)\, dy,~~ \kappa= \left(\frac{1}{|\omega_{0}|}\int_{\omega_{0}}|\nabla_{y}\chi^{0}|^{2}\, dy\right)^{1/2}.$$
\end{theorem}

\begin{proof}
The unfolding operator criterion defined in \ref{def_u.c.i.} are satisfied, and the properties \ref{prop_uci_i} and \ref{prop_uci_ii} hold. Applying unfolding criterion for integrals in the weak formulation \eqref{weak_frmulation_avg_zero}
\begin{align}\label{weak_frmulation_avg_zero_unflding}
    &\int_{\Omega \times \omega_{0}} T_{\ve}(\nabla u_{\ve} )\cdot T_{\ve}(\nabla \phi) \,dy dx' + \frac{1}{\ve}\int_{\Lambda_{\ve}}\nabla u_{\ve}\cdot\nabla \phi\, dx\nonumber\\&~ = -\nu \int_{\Omega \times \omega_{0}} T_{\ve}(J(\frac{x}{\ve})) \cdot (T_{\ve}(\phi)T_{\ve}(\nabla u_{\ve}) + T_{\ve}(u_{\ve})T_{\ve}(\nabla \phi)) \, dydx'\nonumber \\
    &~~~~~~~- \frac{\nu}{\ve}\int_{\hat{\Lambda}_{\ve}} J(\frac{x}{\ve}) \cdot (\phi \nabla u_{\ve} + u_{\ve}\nabla \phi) \,dx.
\end{align}
The apriori estimate for \eqref{spectrl_prob_new_zero_average} gives
\begin{align*}
    \|T_{\ve}(u_{\ve})\|_{L^{2}(\Omega \times \omega_0)}\leq C
, \text{ and } \|T_{\ve}(\nabla u_{\ve})\|_{L^{2}(\Omega \times \omega_0)}\le C.
\end{align*}
Then by Proposition \ref{bvp_grad_conv} there exist $(u(x'),u_{1}(x',y)) \in H^{1}_{0}(\Omega)\times L^{2}(\Omega; H^{1}_{\text{per}}(\omega_{0}))$ such that
\begin{align*}
    &T_{\ve}(u_{\ve}) \rightharpoonup u, \text{weakly in } L^{2}(\Omega; H^{1}_{\text{per}}(\omega_{0})),\\
    &T_{\ve}(\nabla_{x'}u_{\ve}) \rightharpoonup \nabla_{x'}u + \nabla_{y'}u_{1}, \text{ weakly in } L^{2}(\Omega\times\omega_{0}),\\
    &T_{\ve}(\nabla_{x_{n}}u_{\ve}) \rightharpoonup \nabla_{y_{n}}u_{1}, \text{ weakly in } L^{2}(\Omega\times\omega_{0}).
\end{align*}
Choosing the test function $\phi \in H^{1}_{0}(\Omega)$, and passing the limit $\ve\rightarrow 0$ in \eqref{weak_frmulation_avg_zero}
\begin{align}\label{limit_weak_formulation_Omega}
\int_{\Omega\times \omega_{0}}(\nabla_{x'}u + \nabla_{y}u_{1})\cdot \nabla_{x'}\phi\, dy dx' &= -\nu\int_{\Omega\times\omega_{0}}J(y)\cdot (\phi(\nabla_{x'}u + \nabla_{y}u_{1}) + u \nabla_{x'}\phi)\, dydx'\nonumber\\
&=\nu\int_{\Omega\times\omega_{0}}\rho(y) u_{1}\,\phi\, dydx'.
\end{align}
Choosing the oscillating test function in \eqref{weak_frmulation_avg_zero} defined by
$$v_{\ve}(x) = \ve \phi(x')\psi\left(\frac{x}{\ve}\right),$$
where $\phi \in C_{c}^{\infty}(\Omega),~\psi \in H^{1}_{\text{per}}(\omega_{0})$, and passing limit $\ve \rightarrow 0$, we get
\begin{align*}
    \int_{\Omega\times \omega_{0}}(\nabla_{x'}u + \nabla_{y}u_{1})\cdot \phi\nabla_{y}\psi\, dy dx' = -\nu\int_{\Omega\times\omega_{0}}J(y)\cdot (u \phi\nabla_{y}\psi)\, dydx',
\end{align*}
for all $\phi \in C_{c}^{\infty}(\Omega),~\psi \in H^{1}_{\text{per}}(\omega_{0})$. Therefore, we can write 

\begin{align}\label{limit_weak_formulation_Omega_1}
    \int_{\Omega\times \omega_{0}}(\nabla_{x'}u + \nabla_{y}u_{1})\cdot \nabla_{y}\psi\, dy dx' &= -\nu\int_{\Omega\times\omega_{0}}J(y)\cdot (u \nabla_{y}\psi)\, dydx' \nonumber \\ &= \nu\int_{\Omega\times\omega_{0}} \rho(y) u \psi\, dydx'.
\end{align}
for all $\psi \in L^{2}(\Omega; H^{1}_{\text{per}}(\omega_{0}))$. Adding \eqref{limit_weak_formulation_Omega} and \eqref{limit_weak_formulation_Omega_1}, we get
\begin{align}\label{limit_weak_formulation_Omega_2}
    \int_{\Omega\times \omega_{0}}(\nabla_{x'}u + \nabla_{y}u_{1})\cdot (\nabla_{x'} \phi + \nabla_{y}\psi)\, dy dx'  = \nu\int_{\Omega\times\omega_{0}} \rho(y) (u_1 \phi  + u \psi)\, dydx'.
\end{align}

Suppose $u_{1}(x',y) = \chi(y)\cdot\nabla_{x'}u(x') + \nu\chi^{0}(y)u(x')$. Then the gradient is
\begin{align*}
    \nabla_{y}u_{1}(x',y) = \nabla_{y}\chi(y)\nabla_{x'}u(x') + \nu\nabla_{y}\chi^{0}(y)u(x').
\end{align*}
Therefore,
\begin{align*}
     &\int_{\Omega\times \omega_{0}}(I_{n} + \nabla_{y}\chi)\nabla_{x'}u\cdot \nabla_{y}\psi\, dy dx' + \nu\int_{\Omega\times \omega_{0}}\nabla_{y}\chi^{0}\cdot\nabla_{y}\psi u \, dy dx' \\
     &= -\nu \int_{\Omega\times\omega_{0}} J(y)\cdot\nabla_{y}\psi\,u\, dydx'.
\end{align*}
The corrector functions $\chi=(\chi_1,\chi_2,\cdots,\chi_n)$ and $\chi^{0}$ satisfy the following equations
\begin{align}\label{eq:cell_problem_avg_zero_chi}
    \begin{cases}
&-\Delta_{y}\chi_{i}(y) = 0, ~~~\text{in }\omega_{0}\\
&\nabla\chi_{i}(y)\cdot \nu = \nu_{i}, ~~~\text{on } G \cup S^{\pm}\\
&y' \mapsto \chi_{i}(y) \text{ is } 1-\text{periodic}, ~i= 1, \ldots, n-1,
    \end{cases}
\end{align}
$\chi_n=0$ and
\begin{align}\label{eq:cell_problem_avg_zero_chi^0}
    \begin{cases}
        &-\Delta_{y}\chi^{0}(y) = \rho(y), ~~~\text{in }\omega_{0}\\
        &\nabla\chi^0(y)\cdot \nu = 0, ~~~\text{on } G \cup S^{\pm}\\
        &y'\mapsto \chi^{0} \text{ is } 1-\text{periodic.}
    \end{cases}
\end{align}
Then \eqref{limit_weak_formulation_Omega} gives
\begin{align*}
    &\int_{\Omega\times\omega_{0}}(I_n + \nabla_{y}\chi)\nabla_{x'}u\cdot\nabla_{x'}\phi\, dy dx' + \nu\int_{\Omega\times\omega_{0}}\nabla_{y}\chi^{0}\, u \cdot \nabla_{x'}\phi\, dy dx'\\
    &=\nu \int_{\Omega\times\omega_{0}}\rho(y)(\chi(y)\cdot\nabla_{x'}u + \nu \chi^{0}(y)u)\, \phi\, dy dx'.
\end{align*}
Now 
\begin{align*}
    &\int_{\Omega\times\omega_{0}}\nabla_{y}\chi^{0}u\cdot\nabla_{x'}\phi\, dy dx' + \int_{\Omega\times\omega_{0}}\rho(y)\chi\cdot\nabla_{x'}u\,\phi\, dy dx'\\
    &= \int_{\Omega\times\omega_{0}}\nabla_{y}\chi^{0}u\cdot\nabla_{x'}\phi\, dy dx'  - \int_{\Omega\times\omega_{0}}\Delta_{y}\chi^{0}\chi \cdot\nabla_{x'}u\,\phi\, dy dx'\\
    &= \int_{\Omega\times\omega_{0}}\nabla_{y}\chi^{0}\cdot u\nabla_{x'}\phi\, dy dx' + \int_{\Omega}\left(\int_{\omega_{0}}\nabla_{y}\chi^{0}\cdot\nabla_{y}\chi\, dy \right)\cdot\nabla_{x'}u\,\phi\, dy dx'\\
    &= \int_{\Omega\times\omega_{0}}\nabla_{y}\chi^{0}\cdot u\nabla_{x'}\phi\, dy dx' - \int_{\Omega}\left(\int_{\omega_{0}}\nabla_{y}\chi^{0}\cdot\nabla_{y}\chi\, dy\right)\cdot u \nabla_{x'}\phi\, dy dx'\\
    &= \int_{\Omega\times\omega_{0}}\nabla_{y}\chi^{0}\cdot(I_{n} - \nabla_{y}\chi)\,  \cdot u \nabla_{x'}\phi\, dy dx'= 0.
\end{align*}

Substituting the formula of $u_{1}$ and using the equations of $\chi$ and $\chi^{0}$ we derive from \eqref{limit_weak_formulation_Omega}
\begin{align*}
    \int_{\Omega}\left( \frac{1}{|\omega_{0}|}\int_{\omega_{0}}(I + \nabla_{y}\chi)\, dy\right)\nabla_{x'}u \cdot \nabla_{x'}\phi\, dx' = \nu^{2}\kappa^{2}\int_{\Omega}u\, \phi\, dx',
\end{align*}
where $\displaystyle\frac{1}{|\omega_{0}|}\int_{\omega_{0}}\rho(y)\chi^{0}\, dy = \frac{1}{|\omega_{0}|}\int_{\omega_{0}}|\nabla_{y}\chi^{0}|^{2}\, dy := \kappa^{2}$.\\
Therefore
\begin{align*}
    \int_{\Omega}q_{0}\nabla_{x'}u \cdot \nabla_{x'}\phi\, dx' = \nu^{2}\kappa^{2}\int_{\Omega}u\, \phi\, dx',
\end{align*}
where $q_{0} = \frac{1}{|\omega_{0}|}\int_{\omega_{0}}(I + \nabla_{y}\chi)\, dy$, and this is the weak formulation of the following problem

\begin{equation*}
\left\{
\begin{aligned}
 &-\mathrm{div}(q_{0} \nabla_{x'} u) = \nu^{2}\kappa^{2} u,  &&\text{in } \Omega,\\
 &~~~~~~~~~~~~~u(x') = 0, &&\text{on } \partial \Omega.
\end{aligned}
\right.
\end{equation*}
The obtained limit problem \eqref{limit_spectrl_prob_avg_zero} is a spectral problem of a quadratic operator pencil with respect to $\nu$.
   
\end{proof}
\begin{remark}
    The key result in this part is that we have two corrector cell problems to get the limit, and the limit problem is the spectral problem of an operator pencil, which is giving the limit of both the positive and negative eigenvalues of the $\ve$-problem \eqref{orig-prob} in a single equation.
\end{remark}

\section{Conclusion}
The paper addresses the asymptotics of the positive and negative spectrum when the average of the density function is positive, negative, and zero. First, we have introduced the unfolding operator for the perforated thin domain in $ n$-dimensions. We have proved some properties for the convergence of the unfolding operator. Then we have considered the corresponding boundary value problem to the spectral problem and obtained the effective coefficient using the unfolding operator. Next, we have discussed the asymptotics of the positive spectrum for positive average using the boundary value problem. Then we have considered the non-classical part, that is, the asymptotics of the negative spectrum for positive average. We have used the factorization technique, where the original eigenfunction is the product of the principal eigenfunction corresponding to the positive principal eigenvalue of the auxiliary spectral cell problem and an unknown function satisfying another elliptic spectral problem. In these two cases, the limit problems are given by two different spectral problems in $(n-1)$-dimension with homogeneous Dirichlet conditions. The last case is a bit interesting, as when the average is zero, the limit of both the positive and negative spectra is given by a single spectral problem of a quadratic operator pencil in $(n-1)$-dimension with a homogeneous Dirichlet condition.
\section*{Acknowledgments}
The author is sincerely grateful to Prof. Aiyappan Srinivasan for carefully reading the manuscript, checking the proofs, and suggesting corrections. The author also thanks him for his continued encouragement throughout this work.
\section*{Statements and Declarations}
\noindent
\textbf{Competing interests.} The author has no competing interests to declare.\\

\noindent
\textbf{Funding.} The author is supported by a research fellowship from the University Grants Commission (UGC), Government of India.\\

\noindent
\textbf{Data Availability.} Data sharing is not applicable to this article as no datasets were generated or analyzed during the current study.

\bibliography{refs}

\begin{thebibliography}{10}

\bibitem{SA_AC_IP-JDE2026}
S.~Aiyappan, A.~Chattaraj, and I.~Pettersson.
\newblock Homogenization of an indefinite spectral problem arising in population genetics.
\newblock {\em J. Differential Equations}, 470:Paper No. 114426, 34, 2026.
\newblock \href {https://doi.org/10.1016/j.jde.2026.114426} {\path{doi:10.1016/j.jde.2026.114426}}.

\bibitem{SA_AKN_RP-CaclVar-2018}
S.~Aiyappan, A.~K. Nandakumaran, and R.~Prakash.
\newblock Generalization of unfolding operator for highly oscillating smooth boundary domains and homogenization.
\newblock {\em Calc. Var. Partial Differential Equations}, 57(3):Paper No. 86, 30, 2018.
\newblock \href {https://doi.org/10.1007/s00526-018-1354-6} {\path{doi:10.1007/s00526-018-1354-6}}.

\bibitem{Amirat_Chechkin_Gadylshin}
Y.~Amirat, G.~A. Chechkin, and R.~R. Gadyl'shin.
\newblock Spectral boundary homogenization in domains with oscillating boundaries.
\newblock {\em Nonlinear Anal. Real World Appl.}, 11(6):4492--4499, 2010.
\newblock \href {https://doi.org/10.1016/j.nonrwa.2008.11.023} {\path{doi:10.1016/j.nonrwa.2008.11.023}}.

\bibitem{Arrieta_Nakasato_Pereira-JDE2021}
J.~M. Arrieta, J.~C. Nakasato, and M.~C. Pereira.
\newblock The {$p$}-{L}aplacian equation in thin domains: the unfolding approach.
\newblock {\em J. Differential Equations}, 274:1--34, 2021.
\newblock \href {https://doi.org/10.1016/j.jde.2020.12.004} {\path{doi:10.1016/j.jde.2020.12.004}}.

\bibitem{Arrieta_Villanueva_Nakasato-unflding-3D}
J.~M. Arrieta, J.~C. Nakasato, and M.~Villanueva-Pesqueira.
\newblock Homogenization in 3{D} thin domains with oscillating boundaries of different orders.
\newblock {\em Nonlinear Anal.}, 251:Paper No. 113667, 19, 2025.
\newblock \href {https://doi.org/10.1016/j.na.2024.113667} {\path{doi:10.1016/j.na.2024.113667}}.

\bibitem{Arrieta_Villanueva-Pesqueira-JMAA2017}
J.~M. Arrieta and M.~Villanueva-Pesqueira.
\newblock Thin domains with non-smooth periodic oscillatory boundaries.
\newblock {\em J. Math. Anal. Appl.}, 446:130--164, 2017.
\newblock \href {https://doi.org/10.1016/j.jmaa.2016.08.039} {\path{doi:10.1016/j.jmaa.2016.08.039}}.

\bibitem{Papanicolaou_Lions_Bensoussan}
A.~Bensoussan, J.~L. Lions, and G.~Papanicolaou.
\newblock {\em Asymptotic analysis for periodic structures}, volume~5 of {\em Studies in Mathematics and its Applications}.
\newblock North-Holland Publishing Co., Amsterdam-New York, 1978.

\bibitem{BROWN_Lin_JMAA-1980}
K.~Brown and S.~Lin.
\newblock On the existence of positive eigenfunctions for an eigenvalue problem with indefinite weight function.
\newblock {\em Journal of Mathematical Analysis and Applications}, 75:112--120, 1980.
\newblock \href {https://doi.org/10.1016/0022-247X(80)90309-1} {\path{doi:10.1016/0022-247X(80)90309-1}}.

\bibitem{unflding_CRAcad-CiDaGr}
D.~Cioranescu, A.~Damlamian, and G.~Griso.
\newblock Periodic unfolding and homogenization.
\newblock {\em C. R. Math. Acad. Sci. Paris}, 335(1):99--104, 2002.
\newblock \href {https://doi.org/10.1016/S1631-073X(02)02429-9} {\path{doi:10.1016/S1631-073X(02)02429-9}}.

\bibitem{Donato_Cioranescu_Homogenization_book}
D.~Cioranescu and P.~Donato.
\newblock {\em An introduction to homogenization}, volume~17 of {\em Oxford Lecture Series in Mathematics and its Applications}.
\newblock The Clarendon Press, Oxford University Press, New York, 1999.

\bibitem{Donato_Cioranescu_Zaki_unfolding_perforated}
D.~Cioranescu, P.~Donato, and R.~Zaki.
\newblock Periodic unfolding and {R}obin problems in perforated domains.
\newblock {\em C. R. Math. Acad. Sci. Paris}, 342(7):469--474, 2006.
\newblock \href {https://doi.org/10.1016/j.crma.2006.01.028} {\path{doi:10.1016/j.crma.2006.01.028}}.

\bibitem{book_unfolding}
C.~Doina, A.~Damlamian, and G.~Griso.
\newblock {\em The Periodic Unfolding Method}, volume~1 of {\em Series in Contemporary Mathematics}.
\newblock Springer Singapore, 2018.

\bibitem{Donato_Eleanor_Editha_spctrl_two-cmpnt}
P.~Donato, E.~Gemida, and E.~C. Jose.
\newblock Homogenization of an eigenvalue problem in a two-component domain with interfacial jump.
\newblock In {\em Emerging problems in the homogenization of partial differential equations}, SEMA SIMAI Springer Ser., pages 85--114. Springer, Cham, 2021.
\newblock \href {https://doi.org/10.1007/978-3-030-62030-1\_5} {\path{doi:10.1007/978-3-030-62030-1\_5}}.

\bibitem{Donato_Monsurro_Raimondi_Staklov}
P.~Donato, S.~Monsurr\`o, and F.~Raimondi.
\newblock Homogenization of {R}obin and {S}teklov problems in a domain with a thin rough boundary.
\newblock {\em Commun. Pure Appl. Anal.}, 28:24--57, 2026.
\newblock \href {https://doi.org/10.3934/cpaa.2026006} {\path{doi:10.3934/cpaa.2026006}}.

\bibitem{Donato_Perez-Martinez_spctrl-Robin}
P.~Donato and E.~P\'erez-Mart\'inez.
\newblock Homogenization of an eigenvalue problem with a {R}obin condition in perforated domains.
\newblock In {\em Integral methods in science and engineering---study and solutions of mathematical models}, pages 121--135. Birkh\"auser/Springer, Cham, 2026.
\newblock \href {https://doi.org/10.1007/978-3-032-04458-7\_8} {\path{doi:10.1007/978-3-032-04458-7\_8}}.

\bibitem{Gadylshin_Piatnitski_Chechkin}
R.~R. Gadyl'shin, A.~L. Pyatnitski, and G.~A. Chechkin.
\newblock On the asymptotic behavior of the eigenvalues of a boundary-value problem in a planar domain of {S}teklov sieve type.
\newblock {\em Izv. Ross. Akad. Nauk Ser. Mat.}, 82(6):37--64, 2018.
\newblock \href {https://doi.org/10.4213/im8674} {\path{doi:10.4213/im8674}}.

\bibitem{Gaudiello_Gomez_Perez_spctrl-Laplaceian-thin}
A.~Gaudiello, D.~G\'omez, and E.~P\'erez-Mart\'inez.
\newblock A spectral problem for the {L}aplacian in joined thin films.
\newblock {\em Calc. Var. Partial Differential Equations}, 62(4):Paper No. 129, 31, 2023.
\newblock \href {https://doi.org/10.1007/s00526-023-02464-z} {\path{doi:10.1007/s00526-023-02464-z}}.

\bibitem{book_PDE_thin-Hale_Raugel}
J.~K. Hale and G.~Raugel.
\newblock Partial differential equations on thin domains.
\newblock In {\em Differential equations and mathematical physics ({B}irmingham, {AL}, 1990)}, volume 186 of {\em Math. Sci. Engrg.}, pages 63--97. Academic Press, Boston, MA, 1992.
\newblock \href {https://doi.org/10.1016/S0076-5392(08)63376-7} {\path{doi:10.1016/S0076-5392(08)63376-7}}.

\bibitem{Hess_Kato_Comm.PDE}
P.~Hess and T.~Kato.
\newblock On some linear and nonlinear eigenvalue problems with an indefinite weight function.
\newblock {\em Comm. Partial Differential Equations}, 5(10):999--1030, 1980.
\newblock \href {https://doi.org/10.1080/03605308008820162} {\path{doi:10.1080/03605308008820162}}.

\bibitem{Kesavan_spctrl_Part-I}
S.~Kesavan.
\newblock Homogenization of elliptic eigenvalue problems. {I}.
\newblock {\em Appl. Math. Optim.}, 5(2):153--167, 1979.
\newblock \href {https://doi.org/10.1007/BF01442551} {\path{doi:10.1007/BF01442551}}.

\bibitem{Kesavan_spctrl_Part-II}
S.~Kesavan.
\newblock Homogenization of elliptic eigenvalue problems. {II}.
\newblock {\em Appl. Math. Optim.}, 5(3):197--216, 1979.
\newblock \href {https://doi.org/10.1007/BF01442554} {\path{doi:10.1007/BF01442554}}.

\bibitem{Melnyk_spctrl_Neumann_thick_multi-juntn}
T.~A. Mel'nyk.
\newblock Asymptotic analysis of spectral problems in thick multi-level junctions.
\newblock In {\em Integral methods in science and engineering. {V}ol. 1}, pages 205--215. Birkh\"auser Boston, Boston, MA, 2010.
\newblock \href {https://doi.org/10.1007/978-0-8176-4899-2\_21} {\path{doi:10.1007/978-0-8176-4899-2\_21}}.

\bibitem{Melnyk_Popov_BVP_thin-perforation}
T.~A. Mel'nyk and A.~V. Popov.
\newblock Asymptotic analysis of boundary value problems in thin perforated domains with rapidly changing thickness.
\newblock {\em Nel\=\i n\=\i\u in\=\i\ Koliv.}, 13(1):50--74, 2010.
\newblock \href {https://doi.org/10.1007/s11072-010-0101-5} {\path{doi:10.1007/s11072-010-0101-5}}.

\bibitem{NaPaPi-ARMA2011}
S.~A. Nazarov, I.~L. Pankratova, and A.~L. Piatnitski.
\newblock Homogenization of the spectral problem for periodic elliptic operators with sign-changing density function.
\newblock {\em Arch. Ration. Mech. Anal.}, 200:747--788, 2011.
\newblock \href {https://doi.org/10.1007/s00205-010-0370-2} {\path{doi:10.1007/s00205-010-0370-2}}.

\bibitem{Panasenko_Perez_spctrl_rod-structure}
G.~P. Panasenko and E.~P\'erez.
\newblock Asymptotic partial decomposition of domain for spectral problems in rod structures.
\newblock {\em J. Math. Pures Appl. (9)}, 87(1):1--36, 2007.
\newblock \href {https://doi.org/10.1016/j.matpur.2006.10.003} {\path{doi:10.1016/j.matpur.2006.10.003}}.

\bibitem{Pankratova_Pettersson_locally_periodic_spctrl}
I.~Pankratova and K.~Pettersson.
\newblock Spectral asymptotics for an elliptic operator in a locally periodic perforated domain.
\newblock {\em Appl. Anal.}, 94(6):1207--1234, 2015.
\newblock \href {https://doi.org/10.1080/00036811.2014.924110} {\path{doi:10.1080/00036811.2014.924110}}.

\bibitem{PaPi-DCDS-2009}
I.~Pankratova and A.~Piatnitski.
\newblock On the behaviour at infinity of solutions to stationary convection-diffusion equations in a cylinder.
\newblock {\em Discrete Contin. Dyn. Syst. Ser. B}, 11(4):935--970, 2009.
\newblock \href {https://doi.org/10.3934/dcdsb.2009.11.935} {\path{doi:10.3934/dcdsb.2009.11.935}}.

\bibitem{PaPi-JDE-2011}
I.~Pankratova and A.~Piatnitski.
\newblock Homogenization of spectral problem for locally periodic elliptic operators with sign-changing density function.
\newblock {\em J. Differential Equations}, 250(7):3088--3134, 2011.
\newblock \href {https://doi.org/10.1016/j.jde.2011.01.022} {\path{doi:10.1016/j.jde.2011.01.022}}.

\bibitem{K.Pettersson_localization_thin_cylinder}
K.~Pettersson.
\newblock Localization of eigenfunctions in a thin cylinder with a locally periodic oscillating boundary.
\newblock {\em J. Math. Anal. Appl.}, 511(1):Paper No. 126074, 31, 2022.
\newblock \href {https://doi.org/10.1016/j.jmaa.2022.126074} {\path{doi:10.1016/j.jmaa.2022.126074}}.

\bibitem{Vanninathan_spctrl_perforated}
M.~Vanninathan.
\newblock Homogenization of eigenvalue problems in perforated domains.
\newblock {\em Proc. Indian Acad. Sci. Math. Sci.}, 90(3):239--271, 1981.
\newblock \href {https://doi.org/10.1007/BF02838079} {\path{doi:10.1007/BF02838079}}.

\end{thebibliography}
\bibliographystyle{abbrvurl}

\end{document}